\PassOptionsToPackage{cmex10}{amsmath}
\documentclass[11pt]{amsart}
\usepackage[OT1]{fontenc}

\usepackage{amssymb,amsmath,amsthm,mathtools}
\usepackage{geometry}
\usepackage[american]{babel}
\usepackage{setspace}
\usepackage[dvipsnames]{xcolor}
\definecolor{refblue}{RGB}{22,65,112}
\usepackage{tikz}
\usepackage[bookmarksnumbered=true]{hyperref}
\hypersetup{colorlinks=true,linktocpage=true,citecolor=blue,linkcolor=blue,urlcolor=blue}
\hypersetup{pdfauthor={},pdftitle={The sharp conjugate radius bound at infinity for open three-manifolds}}
\AtBeginDocument{\raggedbottom}

\newtheorem{theorem}{Theorem}[section]
\newtheorem{proposition}[theorem]{Proposition}
\newtheorem{lemma}[theorem]{Lemma}
\newtheorem{corollary}[theorem]{Corollary}
\theoremstyle{definition}
\newtheorem{remark}[theorem]{Remark}
\newtheorem*{question}{Question}

\numberwithin{equation}{section}

\DeclareMathOperator{\Scal}{Scal}
\DeclareMathOperator{\Ric}{Ric}
\DeclareMathOperator{\BiRic}{BiRic}
\DeclareMathOperator{\conj}{conj}
\DeclareMathOperator{\dist}{dist}
\DeclareMathOperator{\diver}{div}
\newcommand{\R}{\mathbb R}
\newcommand{\eps}{\varepsilon}
\newcommand{\area}{\operatorname{area}}
\newcommand{\len}{\operatorname{length}}
\newcommand{\dd}{\,d}
\newcommand{\arx}[1]{\href{https://arxiv.org/abs/#1}{arXiv:#1}}
\allowdisplaybreaks[1]
\title[Conjugate radius at infinity]{The sharp conjugate radius bound at infinity for open three-manifolds}

\author{Daoqiang Liu}
\address{Chern Institute of Mathematics \& LPMC, Nankai University, Tianjin 300071, China}
\email{\href{mailto:dqliu@nankai.edu.cn}{dqliu@nankai.edu.cn}}
\urladdr{\href{https://www.dqliu.cn}{www.dqliu.cn}}

\date{}
\DeclareFontShape{OMX}{cmex}{m}{n}{<->cmex10}{}

\begin{document}

\begin{abstract}
Let $M$ be a complete, connected, noncompact Riemannian three-manifold without boundary. We prove that if $\Scal_M\ge\sigma>0$ outside a compact set, then the conjugate radius at infinity satisfies $\conj_\infty(M)\le\pi\sqrt{2/\sigma}$. The round cylinder attains equality. Since $\conj(M)\le\conj_\infty(M)$, this proves the $k=0$ case of Gromov's conjugate radius conjecture for open three-manifolds. For $a>0$, let $L_a=-a\Delta+\Scal$. A lower bound of $\sigma$ on the bottom of the spectrum of $L_a$ at infinity yields the same sharp estimate for $0<a\le16/3$. Under this spectral hypothesis a finite universal bound on $\conj_\infty(M)$ exists if and only if $a<6$. On a closed, connected three-manifold $N$ with infinite fundamental group, $\lambda_1(L_a)\ge\sigma$ for some $0<a\le16/3$ implies $\conj(N)\le\pi\sqrt{2/\sigma}$, with equality precisely when the universal cover is isometric to $S^2(\sqrt{2/\sigma})\times\R$.
\end{abstract}
\maketitle

\section{Introduction}\label{sec:intro}

Gromov's Conjecture~1.A \cite[p.~30]{Gr} predicts, in the case $k=0$, that every open Riemannian $n$-manifold $M$, $n\ge3$, with $\inf_M\Scal_M>0$ satisfies
\[
       \bigl(\inf_M\Scal_M\bigr)\conj(M)^2\le\pi^2(n-1)(n-2).
\]
Here and throughout, an \emph{open} manifold is connected, complete, noncompact and without boundary.

The round cylinder $S^{n-1}(R)\times\R$ attains equality: its scalar curvature is $(n-1)(n-2)/R^2$ and its conjugate radius is $\pi R$. A half great circle in a spherical slice realizes this radius. Translating the slice along the axis places the entire segment outside any prescribed compact set.

In dimension three we prove the conjectured bound for the conjugate radius at infinity, assuming the scalar curvature bound only outside a compact set. For an open set $\Omega\subset M$, let $\conj(\Omega)$ be the infimum of the lengths of nonconstant geodesic segments in $\Omega$ with conjugate endpoints, with $\inf\varnothing=+\infty$. The \emph{conjugate radius at infinity} is
\[
 \conj_\infty(M)=\sup_{K\subset M\ \mathrm{compact}}\conj(M\setminus K)
               =\liminf_{x\to\infty}\conj_x(M),
\]
where $\conj_x(M)$ restricts the infimum to segments starting at $x$. Indeed, segments of uniformly bounded length escape every compact set if and only if their initial points do.

\begin{theorem}\label{thm:pointwise}
Let $M$ be an open three-manifold. If $\Scal_M\ge\sigma>0$ outside a compact set, then
\[
       \conj(M)\le\conj_\infty(M)\le\pi\sqrt{\frac{2}{\sigma}}.
\]
Both inequalities are equalities on $S^2(\sqrt{2/\sigma})\times\R$.
\end{theorem}

Shen \cite{Sh} conjectured that $\Scal_M\ge n(n-1)$ on an open $n$-manifold forces $\conj(M)<\pi$. In dimension three, for $\Scal_M\ge6$, Richard \cite{Ri} bounded the injectivity radius by $2\pi/3$, and Ge and Li \cite[Theorem~1.1]{GL} proved the same bound for the conjugate radius, settling Shen's conjecture in this dimension. If $\Scal_M\ge6$ only outside a compact set, R.~Li's bi-Ricci estimate \cite[Theorem~4.1, (31)--(32)]{RL} gives $\liminf_{t\to\infty}\conj_{\gamma(t)}(M)\le2\pi/3$ along every continuous proper ray $\gamma$. The sharp bound $\pi/\sqrt3$ in Theorem~\ref{thm:pointwise} concerns the unrestricted liminf. Our argument does not give this sharper bound along a prescribed ray.

Averaging the index form over the unit tangent bundle, Green \cite[\S~5]{Gre} proved $\conj(M)\le\pi$ on closed $n$-manifolds of average scalar curvature at least $n(n-1)$. Kwong \cite{Kw} extended this estimate to complete manifolds of finite volume under an integrability assumption on the negative part of $\Ric_M(v,v)$. The cylinder has infinite volume, but the bottom of the spectrum of $-\Delta$ is still zero. Under $\Scal_M\ge n(n-1)$, Ge and Zhang \cite[arXiv v1, Theorem~0.4]{GZ} showed that this vanishing suffices for $\conj(M)\le\pi$, replacing the Ricci lower bound and subexponential volume growth assumed by Shen \cite{Sh}.

Under the same pointwise bound and $\Ric_M\ge0$, Zhu \cite{Zhu} obtained $\conj(M)\le\pi$, and C.~Li \cite[Theorem~1.2]{CL} sharpened this to $\pi\sqrt{(n-2)/n}$ for $n\ge3$. Along a great circle in a cylindrical slice, the axial direction contributes nothing to the curvature term in the index form. C.~Li uses vector fields of small energy to retain $n-2$ normal directions in Green's argument \cite[Lemma~2.2 and \S~3]{CL}. In dimension three we obtain the same constant without a Ricci bound.

\subsection{Lifting a two-sphere through a single exponential map}\label{sec:single-lift}
We first explain the pointwise case. Sections~\ref{sec:ambient} and~\ref{sec:examples} derive both the pointwise and the spectral bounds from a single estimate on annuli.

Assume for now that $M$ is oriented and fix $o\in M$. For each $0<\eps<\sigma/2$, the construction of Ge and Li \cite[Lemma~2.4]{GL}, extended to exterior curvature bounds by R.~Li \cite[Proposition~3.1]{RL}, gives embedded two-spheres $(\Sigma,g)$ arbitrarily far from $o$ with
\[
 [\Sigma]\ne0\quad\text{in }H_2(M\setminus\{o\};\R),\qquad
 \lambda:=\lambda_1(-\Delta_\Sigma+K_\Sigma)>\frac{\sigma}{2}-\eps.
\]
Here $K_\Sigma$ is the Gaussian curvature of the induced metric, $\Delta=\diver\nabla$, and $\lambda_1$ denotes the lowest eigenvalue. Since $\BiRic=\Scal_M/2$ and $\Ric_\Sigma=K_\Sigma g$, testing the supersolution inequality in \cite[(16)--(17)]{RL} against a positive first eigenfunction gives the spectral bound. The constant test function and Gauss--Bonnet then force the oriented surface to be a sphere.

On a round slice $\lambda=R^{-2}$, so the target is $\pi/\sqrt\lambda$. To see where the lifting argument of Ge and Li \cite[Lemma~2.3]{GL} loses this constant, fix $x\in\Sigma$ and choose $0<\rho<\min\{\conj_x(M),d_M(x,o)\}$ with $\partial B_\rho(0)$ transverse to $\exp_x^{-1}(\Sigma)$. In the closed tangent ball, consider the component of $\exp_x^{-1}(\Sigma)$ through $0$ with the pullback metric. If its boundary were empty, it would cover $\Sigma$ diffeomorphically by simple connectivity. Radial contraction would then make $\Sigma$ null-homotopic in $M\setminus\{o\}$, contrary to $[\Sigma]\ne0$. By the Gauss lemma the intrinsic distance from $0$ to the boundary is at least $\rho$. Applying the Schoen--Yau inradius estimate \cite[pp.~577--578]{SY} to the lifted first eigenfunction, as in \cite[Lemma~2.1]{GL}, gives only
\[
            \rho\le\frac{2\pi}{\sqrt{3\lambda}}.
\]
The factor $2/\sqrt3$ is sharp even for disks carrying a positive supersolution. Hu, Xu, and Zhang \cite[arXiv v3, Theorem~2.3]{HXZ} construct two-spheres with $\lambda_1(-\Delta+K)\ge1$ and diameters $d\to2\pi/\sqrt3$. Choose $p,q$ realizing $d$ and remove a small open normal ball of radius $s$ about $p$. The positive first eigenfunction $u$ still satisfies $(-\Delta+K)u\ge u$ on the remaining disk. The intrinsic distance from $q$ to the boundary is $d-s$ by the triangle inequality and a minimizing geodesic to $p$. Letting $s\to0$ along the sequence proves sharpness.

\subsection{Two disks with a common exponential cone}\label{sec:separator-intro}
We keep the sphere but lift only a separating curve. Fix $r>0$ and suppose every geodesic segment of length less than $r$ joining points of $\Sigma$ avoids $o$ and has nonconjugate endpoints. Then every smooth simple closed curve $C$ cutting $\Sigma$ into disks of areas $A_1,A_2$ satisfies
\begin{equation}\label{eq:separator}
  2r\le\max\big\{\len_g(C),\sqrt{2\pi A_1},\sqrt{2\pi A_2}\big\}.
\end{equation}
No eigenvalue enters this comparison. For an equator in a round slice, $A_1=A_2=2\pi R^2$ and all three terms equal $2\pi R$.

Suppose that $\len_g(C)<2r$ and $A_1,A_2<2r^2/\pi$. From $x\in C$, traverse $C$ in opposite directions for half its length. Both arcs lift through $\exp_x$ from $0$. Their terminal vectors have the same image, but local invertibility alone does not imply that they agree.

If they agree, radial contraction followed by $\exp_x$ gives a cone over $C$ in $M\setminus\{o\}$. Even then, capping either disk with this cone could give a nonzero homology class. Proposition~\ref{prop:disk} rules out both obstructions. The two classes thus vanish, yet their sum is $[\Sigma]\ne0$ because the oppositely oriented cones cancel.

To compare a disk with its cone, cut it along a chord. The chord and the two boundary arcs give three paths with the same endpoints. If each pair has total length less than $2r$, we can choose a base point on the longest path so that all three routes to one endpoint are shorter than $r$. This lets us match the cones along the cut, so a failure of comparison persists on at least one piece (Section~\ref{sec:cones}).

A disk of perimeter $L$ with no shortcut between boundary points has at least the area $L^2/(2\pi)$ of the corresponding round hemisphere \cite{GrFill,Iv}. For $L<2r$ a fixed area deficit forces a cut shortening both perimeters uniformly, but the retained piece may lose arbitrarily little area. Among counterexamples with $L<2r$ we therefore minimize first area and then limiting perimeter. Uniform shortening contradicts the second choice, so the limits satisfy
\[
              L_*^2/(2\pi)\le A_*<2r^2/\pi.
\]
If $A_*>0$, the gap $L_*<2r$ leaves room for a second cut removing a definite amount of area whichever piece we retain. If $A_*=0$, then $L_*=0$ and the disks and their cones eventually lie in contractible balls. Both cases give a contradiction (Section~\ref{sec:disks}).

An area bisector minimizes the larger of the two area terms in \eqref{eq:separator}. The constant test function and Gauss--Bonnet give $\lambda\area_g(\Sigma)\le4\pi$, so for a bisector
\[
 \sqrt{2\pi A_1}=\sqrt{2\pi A_2}=\sqrt{\pi\area_g(\Sigma)}
 \le\frac{2\pi}{\sqrt\lambda}.
\]
To control the length, we minimize perimeter weighted by a positive first eigenfunction while prescribing half the unweighted area. The second variation gives a connected boundary of length at most $2\pi/\sqrt\lambda$ (Proposition~\ref{prop:curve}). Thus \eqref{eq:separator} yields $r\sqrt\lambda\le\pi$.

Now take $r>\pi\sqrt{2/\sigma}$ and a compact set $K\subset M$. Choose $\Sigma$ with $\lambda>\pi^2/r^2$ and $\dist(\Sigma,K\cup\{o\})>r/2$. Every segment of length less than $r$ joining points of $\Sigma$ misses $K\cup\{o\}$, since each of its points lies within $r/2$ of one endpoint. But $r\sqrt\lambda>\pi$, so one such geodesic segment must have conjugate endpoints.

\subsection{A sharp eigenvalue bound on a two-sphere}
To control the area terms in \eqref{eq:separator} we need only $\lambda A_i\le2\pi$. Allowing unequal areas lets us raise the coefficient of $-\Delta_\Sigma$ from $1$ to $3$. Write
\[
          \lambda_\Sigma(b)=\lambda_1(-b\Delta_\Sigma+K_\Sigma),
          \qquad b>0.
\]
We use ordinary singular homology and allow maps into manifolds of any dimension.

\begin{theorem}\label{thm:spectral}
Let $(\Sigma,g)$ be a Riemannian two-sphere with $\lambda_\Sigma(3)>0$. Let $f:\Sigma\to M$ be a smooth length nonincreasing map into a complete Riemannian manifold and let $U\subset M$ be open with $f(\Sigma)\subset U$ and $f_*[\Sigma]\ne0$ in $H_2(U;\R)$. Fix $r>0$. Assume that for every $x\in f(\Sigma)$ and every $V\in T_xM$ with $|V|<r$ and $\exp_x V\in f(\Sigma)$ we have
\begin{equation}\label{eq:exp}
   \ker d(\exp_x)_V=\{0\},\qquad
   \exp_x(tV)\in U\quad (0\le t\le1).
\end{equation}
Then
\[
           r^2\lambda_1(-3\Delta_g+K_g)\le\pi^2.
\]
If equality holds, $(\Sigma,g)$ is round of curvature $\lambda_\Sigma(3)$ and $f$ is a totally geodesic isometric immersion.
\end{theorem}

Only segments with both endpoints in $f(\Sigma)$ enter \eqref{eq:exp}. Neither $f$ nor the exponential maps need be injective. A round slice in $U=M=S^2(R)\times\R$ gives equality for $r=\pi R$. By monotonicity of $\lambda_\Sigma(b)$, the bound and its equality statement hold for $0<b\le3$ whenever $\lambda_\Sigma(b)>0$.

Let $w>0$ be a first eigenfunction for $\lambda=\lambda_\Sigma(3)$. In the conformal metric $w^6g$ we choose an embedded closed geodesic $C$ of index one. Gauss--Bonnet on each side gives $\lambda A_i\le2\pi$. Doubling the phase of an antiperiodic function gives two test functions for the index form. At $b=3$ the radial derivative term exactly offsets the cost of the conformal change, yielding $\lambda\len_g(C)^2\le4\pi^2$ (Section~\ref{sec:curve}). Proposition~\ref{prop:separator} gives the inequality. At equality a lifted half-circle may reach radius $r$, where \eqref{eq:exp} gives no information. Section~\ref{sec:combine} recovers the metric and the map in this limiting case.

\subsection{The spectral bound at infinity}\label{sec:mainest}
For $a>0$ let $L_a=-a\Delta+\Scal$. Its Dirichlet spectral bottom on an open set $\Omega\subset M$ and its \emph{spectral bottom at infinity} are, respectively,
\[
 \lambda_a^D(\Omega)=\inf_{0\ne z\in C_c^\infty(\Omega)}
 \frac{\int_\Omega(a|\nabla z|^2+\Scal_M z^2)\dd V}
      {\int_\Omega z^2\dd V},\qquad
 \Lambda_{a,\infty}(M)=\sup_{K\subset M\ \mathrm{compact}}
                      \lambda_a^D(M\setminus K).
\]
A pointwise lower bound outside a compact set gives the same lower bound for $\Lambda_{a,\infty}(M)$ for every $a>0$. For each fixed $a>0$, however, there are metrics on $S^2\times\R$ with $\Lambda_{a,\infty}>0$ and negative scalar curvature arbitrarily far out (Section~\ref{sec:models}).

\begin{theorem}\label{thm:exterior}
Let $M$ be an open three-manifold. If $\Lambda_{a,\infty}(M)\ge\sigma>0$ for some $0<a\le16/3$, then
\[
                \conj_\infty(M)\le\pi\sqrt{2/\sigma}.
\]
The constant is sharp for every such $a$.
\end{theorem}

By monotonicity of $\Lambda_{a,\infty}$ in $a$, it suffices to take $a=16/3$. The stability inequality for weighted $\mu$-bubbles \cite{ChL} then gives precisely the surface coefficient $8/(8-a)=3$ \cite[\S~2.3, Case~II]{CS}. For oriented $M$, Lemma~\ref{lem:far} on wide annuli gives spheres as in Section~\ref{sec:single-lift} with $\lambda_\Sigma(3)$ in place of $\lambda$. Theorem~\ref{thm:spectral} now replaces the bisector estimate in Section~\ref{sec:separator-intro}. Section~\ref{sec:examples} also treats nonorientable $M$.

In particular, if $\Lambda_{a,\infty}=+\infty$ for some $0<a\le16/3$, then $\conj_\infty=0$.

\subsection{Local bounds and the threshold for finiteness}
Keeping track of the width of the annulus also locates the conjugate segments. For $0<a<6$ set
\begin{equation}\label{eq:constants}
 b_a=\frac8{8-a},\qquad \kappa_a=\frac{6-a}{8-a},\qquad
 C_a=\min\left\{\frac32,\max\left\{1,\frac1{4\kappa_a}\right\}\right\}.
\end{equation}
The sphere construction requires $\kappa_a>0$ to control the finite-width error, whereas the length estimate retains the cylindrical constant for $b_a\le3$. For $3<b_a<4$, Section~\ref{sec:curve} gives the factor $1/(4-b_a)=1/(4\kappa_a)$ in the squared radius bound. An area partition gives $3/2$ independently of $b_a$ (Proposition~\ref{prop:uniform}). Taking the better bound gives $C_a$.

\begin{theorem}\label{thm:local}
Let $M$ be an open three-manifold, $0<a<6$, $o\in M$ and $0<r<R$. Suppose that no nonconstant geodesic segment of length less than $r$ with conjugate endpoints is contained in $B_R(o)$. Then
\begin{equation}\label{eq:localball}
 \lambda_a^D(B_R(o))\le \frac{2 C_a\pi^2}{r^2}
                 +\frac{2\pi^2}{\kappa_a(R-r)^2}.
\end{equation}
\end{theorem}

For $0<a\le16/3$ the right side is at most $2\pi^2/r^2+8\pi^2/(R-r)^2$. Proposition~\ref{prop:annulus} gives the same bound for the Dirichlet spectral bottom of the smaller annulus $r/2<d(o,\cdot)<R-r/2$. A geodesic segment of length less than $r$ joining points of this annulus may leave it but must stay in $B_R(o)$. In the annular estimate the width coefficient is sharp for $4\le a<6$, and both terms are simultaneously sharp for $a=4$ (Section~\ref{sec:width}).

\begin{corollary}\label{cor:finite}
Let $M$ be an open three-manifold and $0<a<6$. If $\Lambda_{a,\infty}(M)\ge\sigma>0$, then
\begin{equation}\label{eq:finite}
 \conj_\infty(M)\le \pi\sqrt{2 C_a/\sigma}\le\pi\sqrt{3/\sigma}.
\end{equation}
For every $r>\pi\sqrt{2C_a/\sigma}$ and
\begin{equation}\label{eq:netradius}
 R>r+\pi\sqrt{\frac{2}{\kappa_a(\sigma-2C_a\pi^2/r^2)}},
\end{equation}
every ball of radius $R$ centered outside a sufficiently large compact set contains a nonconstant geodesic segment of length less than $r$ with conjugate endpoints.
\end{corollary}

For $16/3<a<28/5$, $C_a=(8-a)/(4(6-a))$; for $28/5\le a<6$, $C_a=3/2$. Thus \eqref{eq:finite} stays uniform as $a\uparrow6$. At $a=6$ the complete metric $dt^2+e^{t^2}g_{T^2}$ on $\R\times T^2$, with $g_{T^2}$ flat, has $\Lambda_{6,\infty}=2$ and no conjugate points (Proposition~\ref{prop:endpoint}). Scaling and monotonicity exclude a finite universal bound for every $a\ge6$.

\subsection{The cylindrical constant and rigidity}
On a closed manifold with infinite fundamental group, lifting a positive first eigenfunction to the universal cover gives the bound by Theorem~\ref{thm:exterior}. For rigidity we replace the spheres escaping to infinity by a single sphere minimizing weighted area and apply Theorem~\ref{thm:spectral} to its nearby deformations, following Bray, Brendle, and Neves \cite{BBN}.

\begin{corollary}\label{cor:closed}
Let $N$ be a closed, connected Riemannian three-manifold with infinite fundamental group. If $\lambda_1(-a\Delta_N+\Scal_N)\ge\sigma>0$ for some $0<a\le16/3$, then
\[
                 \conj(N)\le\pi\sqrt{2/\sigma}.
\]
Equality holds if and only if the Riemannian universal cover of $N$ is isometric to $S^2(\sqrt{2/\sigma})\times\R$ with the product metric.
\end{corollary}

For $\Scal_N\ge\sigma$ this gives the bound in Gromov's Conjecture~1.A for $k=1$ \cite[p.~30]{Gr}: $H_1(N;\mathbb Q)\ne0$ implies that $\pi_1(N)$ is infinite, but not conversely, even at equality (Section~\ref{sec:closed}).

The threshold $b=3$ is sharp for the circle inequality (Remark~\ref{rem:circle-threshold}). Whether the resulting restriction $a\le16/3$ is necessary for the geometric bound remains open.

\begin{question}
Let $M$ be an open three-manifold with $\Lambda_{a,\infty}(M)\ge\sigma>0$ for some $16/3<a<6$. Must $\conj_\infty(M)\le\pi\sqrt{2/\sigma}$?
\end{question}

\subsection{Plan of the paper}
In Section~\ref{sec:curve} we construct a short separating curve and control the areas of the two complementary disks. Sections~\ref{sec:cones} and~\ref{sec:disks} compare a disk with its exponential cone. We combine these results in Section~\ref{sec:combine} to prove Theorem~\ref{thm:spectral}, including the equality case. Section~\ref{sec:ambient} constructs homologically nontrivial two-spheres in annuli. In Section~\ref{sec:examples} we apply the two-sphere inequality to these surfaces to obtain the local bounds and the estimates at infinity. We also examine their sharpness. Finally, Section~\ref{sec:closed} uses the equality case of Theorem~\ref{thm:spectral} to prove rigidity in Corollary~\ref{cor:closed}.

\section{Spectral bounds for separating curves on a two-sphere}\label{sec:curve}

We choose a closed geodesic in a conformal metric. Its geodesic equation controls both complementary areas, and its index controls its length, all in the original metric. For $0<b<4$ set
\[
                 P_b=\max\{1,(4-b)^{-1}\}.
\]

\begin{proposition}\label{prop:curve}
Let $(\Sigma,g)$ be a Riemannian two-sphere, $0<b<4$, and $\lambda=\lambda_\Sigma(b)>0$. There is a smooth embedded circle $C$ separating $\Sigma$ into two disks $D_1,D_2$ such that
\[
 \len_g(C)\le2\pi\sqrt{P_b/\lambda},\qquad
 \area_g(D_i)\le\frac{2\pi}{\lambda}\quad (i=1,2).
\]
If $b=1$, one can instead prescribe the area of one disk and retain the length bound: for every $0<A<\area_g(\Sigma)$ there is a smooth embedded circle of length at most $2\pi/\sqrt\lambda$ bounding a disk of area $A$.
\end{proposition}

The index condition and stability at prescribed area lead to the same quadratic form on a circle, but with different mean-zero constraints. We therefore allow an arbitrary positive weight in the next lemma.

\begin{lemma}\label{lem:circle}
On a circle of length $L$ with arclength $s$, let $v$ be smooth and real, $dm$ a smooth positive measure, $c>0$ and $0<b<4$. Put $\gamma_b=1/b-1/4$. Suppose that for every smooth real $\psi$ with $\int\psi\,dm=0$ one has
\begin{equation}\label{eq:circle-form}
 0\le \int_0^L\left[(\psi')^2+v'\psi\psi'
              -\left(c+\gamma_b(v')^2\right)\psi^2\right]\dd s.
\end{equation}
Then $L^2 c\le4\pi^2P_b$.
\end{lemma}

\begin{proof}
Let $F$ be a smooth complex function with $\int F\,dm=0$ and $R=|F|>0$. Set $d=(4\gamma_b)^{-1}=b/(4-b)$. Adding \eqref{eq:circle-form} for the real and imaginary parts of $F$ and completing the square in $v'$, we get
\[
 c\int_0^L R^2\dd s\le
 \int_0^L\bigl(|F'|^2+v'RR'-\gamma_b(v')^2R^2\bigr)\dd s
 \le\int_0^L\bigl(|F'|^2+d(R')^2\bigr)\dd s.
\]

Put $k=2\pi/L$. Subtracting the $dm$-mean from $e^{iks}$ enforces the constraint but generally makes the modulus vary. At $b=3$ we have $d=3$, and halving the phase absorbs the extra term: writing $F=Re^{2i\theta}$ locally and $G=Re^{i\theta}$, we obtain
\[
 |F'|^2+3(R')^2=4\bigl((R')^2+R^2(\theta')^2\bigr)=4|G'|^2.
\]
If $F$ winds once around zero, $G$ is antiperiodic. We therefore form $G$ from the two lowest antiperiodic modes and double its phase to recover $F$. For $p\in\mathbb C$ with $|p|\le1$, put
\[
 G_p=e^{iks/2}-p e^{-iks/2},\qquad F_p=\frac{G_p^2}{|G_p|},
\]
with $F_p=0$ at zeros of $G_p$. Then $F_p$ is periodic and $p\mapsto\int F_p\,dm$ is continuous on the closed unit disk. On its boundary $G_p^2=-p|G_p|^2$, so
\[
 \int F_p\,dm=-p\int |G_p|\,dm\ne0\qquad (|p|=1).
\]
The boundary map has winding number one about zero, so the integral vanishes for some $|p|<1$. Fix this $p$ and put $F=F_p$, $G=G_p$. Then $F$ is smooth and $R=|F|=|G|>0$. Since $|R'|\le|G'|$, the phase identity gives
\[
 |F'|^2+d(R')^2\le\big(4+\max\{0,d-3\}\big)|G'|^2=4P_b|G'|^2.
\]
Finally, $G''=-k^2G/4$ and $G,G'$ are antiperiodic. Integration by parts gives
\[
 c\int_0^L R^2\dd s\le4P_b\int_0^L|G'|^2\dd s
 =P_b k^2\int_0^L R^2\dd s.\qedhere
\]
\end{proof}

\begin{proof}[Proof of Proposition~\ref{prop:curve}]
Let $w>0$ be a first eigenfunction of $-b\Delta_g+K_g$. To turn the eigenvalue equation into a curvature identity, put $v=b\log w$ and $h=e^{2v}g$ as in \cite[arXiv v2, \S~4.1]{Xu}. Then
\begin{equation}\label{eq:conformal}
 K_h=e^{-2v}(K_g-\Delta_g v)=\lambda e^{-2v}+b^{-1}|dv|_h^2>0.
\end{equation}
Ko's index bound for an arbitrary Riemannian two-sphere \cite[arXiv v2, Corollary~1.4]{Ko}, applied with $k=1$, gives an embedded closed $h$-geodesic $C$ of index at most one. Gauss--Bonnet on each of the disks $D_i$ bounded by $C$ yields
\[
 2\pi=\int_{D_i}K_h\dd A_h
 =\lambda\area_g(D_i)+b^{-1}\int_{D_i}|dv|_g^2\dd A_g.
\]
This gives the two area bounds without requiring the areas to be equal.

Write $\tau$ for $h$-arclength. The index form of $C$ is
\[
 Q(\zeta)=\int_C(\zeta_\tau^2-K_h\zeta^2)\dd\tau.
\]
Since $Q(1)<0$, the index is exactly one, and $Q$ is nonnegative on the hyperplane $\int_C K_h\zeta\dd\tau=0$. Otherwise $1$ and a negative direction in this hyperplane would span a negative definite plane. With $s$ denoting $g$-arclength and $n$ a $g$-unit normal to $C$, the substitution $\zeta=e^{v/2}\psi$ and \eqref{eq:conformal} give
\[
 Q(e^{v/2}\psi)=\int_C\left[(\psi')^2+v'\psi\psi'
 -\left(\lambda+\gamma_b(v')^2+b^{-1}(nv)^2\right)\psi^2\right]\dd s.
\]
Indeed, $d\tau=e^v ds$ and the derivative term becomes $(\psi'+v'\psi/2)^2\dd s$. Dropping the nonpositive normal derivative term gives \eqref{eq:circle-form} with $c=\lambda$ and $dm=K_h e^{v/2}\dd\tau$. Lemma~\ref{lem:circle} proves the first assertion.

To prescribe the area when $b=1$, we replace the index condition by stability under variations preserving $g$-area. Now $v=\log w$ and $K_h=\lambda e^{-2v}+|dv|_h^2$. Among sets of finite perimeter with $\area_g(D)=A$, minimize the weighted perimeter $\int_{\partial^*D}w\dd s_g$, which is ordinary perimeter in $h$. For related perimeter and volume weights see \cite[arXiv v4, \S~3]{AX}. Smooth competitors exist by taking sublevel sets of a height function pulled back from the round sphere. Compactness for sets of finite perimeter and lower semicontinuity give a minimizer since $g$ and $h$ are uniformly equivalent on $\Sigma$. For $\bar g=e^{-2v}g$ we have
\[
  \dd A_g=e^{2v}\dd A_{\bar g},\qquad
  e^v\dd s_g=e^{2v}\dd s_{\bar g}.
\]
Both functionals therefore use the same smooth positive density. In hypersurface dimension one, Morgan's regularity theorem \cite[Corollary~3.7 and \S~3.10]{Mo} gives a representative of $D$ with smooth embedded boundary.

Let $\nu$ be the outward $h$-unit normal and set $H=\diver_{\partial D,h}\nu$, $\omega=e^{-2v}$. Since $dA_g=\omega\dd A_h$, stationarity gives $H=\mu\omega$ with the same constant $\mu$ on all components. For normal speed $\zeta$ in $h$ we have
\[
 \dot H=-\zeta_{\tau\tau}-(K_h+H^2)\zeta,\qquad
 \dot\omega=-2\omega\nu(v)\zeta.
\]
Every speed with $\int_{\partial D}\omega\zeta\dd\tau=0$ extends to an area-preserving variation: the constant speed $1$ has strictly positive area derivative, so it provides a correction by the implicit function theorem. Differentiating $H-\mu\omega$ gives the second variation inequality
\[
 0\le\int_{\partial D}\left[\zeta_\tau^2-
          (K_h+H^2-2H\nu(v))\zeta^2\right]\dd\tau.
\]
Again set $\zeta=e^{v/2}\psi$. For $\int_{\partial D}e^{-v/2}\psi\dd s=0$ we obtain
\[
 0\le\int_{\partial D}\left[(\psi')^2+v'\psi\psi'
 -\left(\lambda+\tfrac34(v')^2+e^{2v}(\nu(v)-H)^2\right)\psi^2\right]\dd s.
\]
If there were several components, we could choose $\psi$ constant on each, with opposite signs on two of them and zero elsewhere, so that the weighted mean vanishes. Then $\psi'=0$ and $\lambda>0$ make the right side strictly negative. Thus $\partial D$ is a single circle and $D$ is a disk. Dropping the last square gives \eqref{eq:circle-form} with $b=1$, $c=\lambda$ and $dm=e^{-v/2}\dd s$. Lemma~\ref{lem:circle} gives the length bound for every prescribed area.
\end{proof}

\begin{remark}\label{rem:circle-threshold}
The threshold $b=3$ is sharp for the implication \eqref{eq:circle-form} $\Rightarrow L^2c\le4\pi^2$ with arbitrary positive $dm$. On a circle of length $2\pi$ put
\[
 e^{is/2}-p e^{-is/2}=R e^{it/2},\qquad v=6\log R,\qquad
 dm=\frac{t'}R\dd s,\qquad 0<p<1.
\]
Choose the continuous phase with $t(0)=0$. Since $e^{is/2}-pe^{-is/2}=e^{is/2}(1-pe^{-is})$ and the second factor has positive real part, $t(2\pi)-t(0)=2\pi$. Differentiation gives $R^2t'=1-p^2$ and $4R''/R=(t')^2-1$. Write $\psi=R y(t)$. The constraint becomes $\int_0^{2\pi}y\dd t=0$. For $c=1$ and $b=3$, integration by parts rewrites the right side of \eqref{eq:circle-form} as
\[
 \int_0^{2\pi}\!\big[(\psi')^2-(1+3R''/R)\psi^2\big]\dd s
   =(1-p^2)\int_0^{2\pi}(y_t^2-y^2)\dd t\ge0.
\]
Indeed, integrating the mixed term in $(\psi')^2$ leaves the potential $-(R^2+4RR'')y^2=-R^2(t')^2 y^2$. The change of variable uses $R^2t'=1-p^2$, and the inequality is Wirtinger's. For $3<b<4$ the form increases by $(1/12-\gamma_b)\int_0^{2\pi}(v')^2\psi^2\dd s$, strictly positive for nonzero $\psi$ since $v'$ has only isolated zeros. The full form at $c=1$ therefore has positive infimum on the constrained $L^2$ unit sphere. Indeed, after integration by parts any minimizing sequence is bounded in $H^1$ and has a strongly $L^2$-convergent subsequence. The limit attains the infimum by weak lower semicontinuity, and the preceding inequalities hold on $H^1$ by density. Thus \eqref{eq:circle-form} still holds for some $c>1$. This example concerns the circle inequality alone; it does not preclude a different choice of separating curve.
\end{remark}

\section{Closed boundary lifts and gluing of exponential cones}\label{sec:cones}

To make the cones agree along a cut, we need to move the base point of the exponential map without changing the homology class of the capped disk.

Throughout this section and Section~\ref{sec:disks}, let $f:\Sigma\to M$ be a smooth length nonincreasing map from a Riemannian two-sphere into a complete manifold. Fix an open set $U\supset f(\Sigma)$ and $r>0$ such that \eqref{eq:exp} holds for all $x\in f(\Sigma)$. We measure lengths and areas on $\Sigma$ in $g$, omitting the subscript when there is no ambiguity. Since $f$ may identify points or collapse arcs, all boundary maps retain their parametrizations.

All paths we lift lie in $f(\Sigma)$, and all exponential maps are based there. The radial segments forming the cones may leave $f(\Sigma)$, but both endpoints lie in it. Thus \eqref{eq:exp} keeps each such segment in $U$ without any assumption on longer vectors or on vectors ending off $f(\Sigma)$.

\subsection{Lifts of short paths with varying initial point}

Let $\alpha:[0,1]\to\Sigma$ be piecewise smooth with $\len_g(\alpha)<r$, and set $x=f(\alpha(0))$. We claim that there is a unique continuous lift $V:[0,1]\to B_r(0)$ with
\[
      V(0)=0,\qquad \exp_x V(t)=f(\alpha(t)).
\]
Local inverses give existence near zero and uniqueness wherever the lift exists. By the Gauss lemma, radial displacement in the tangent ball is bounded by the length traversed in $M$. In particular,
\[
 |V(t)|\le\len_M((f\circ\alpha)|_{[0,t]})\le\len_g(\alpha)<r.
\]
Thus the lift stays in a compact subball. At a putative first failure of continuation, take a subsequence of lifted points converging to a vector $V_*$ in that subball. At the limiting parameter $t_*$ we have $\exp_x V_*=f(\alpha(t_*))\in f(\Sigma)$, so \eqref{eq:exp} gives local invertibility at $V_*$ itself. The image path eventually stays in the image of an inverse chart about $V_*$. Once the lift enters that chart at a subsequence time, uniqueness continues it along this branch through the limiting time.

For gluing we need to vary the initial point of the path. To compare lifts in different tangent spaces, consider
\begin{equation}\label{eq:joint}
      E:TM\longrightarrow M\times M,\qquad E(x,V)=(x,\exp_x V).
\end{equation}
Its differential is block triangular with diagonal blocks the identity and $d(\exp_x)_V$, so $E$ is locally invertible along the lift. Subdivide the parameter interval so that each lifted subarc lies in an inverse chart of $E$. For a continuous family of paths of length less than $r$, nearby paths use the same branch on the first subinterval, since their lifts also start on the zero section. At each subdivision point the two adjacent branches agree near the lifted point. Continuing over the finitely many subintervals proves continuous dependence of the lift.

\subsection{Closed lifts and exponential cones}\label{sec:match}

Let $C$ be a simple piecewise smooth circle of length $L<2r$. Choose a root $o\in C$ and a point $y\in C$ so that both arcs from $o$ to $y$ have length less than $r$; the half-length point always works. Lift the two image paths from $0_{f(o)}$. Both terminal vectors exponentiate to $f(y)$. We say that $C$ has a \emph{closed lift} if the terminal vectors agree.

This condition depends only on $C$. Fix an orientation. The possible pairs of a root and a forward arclength from the root to the splitting point form the connected space
\[
            C\times\big(\max\{0,L-r\},\min\{r,L\}\big).
\]
Equality of the terminal vectors is closed by continuity. It is also open: near a pair where they agree, both vectors lie in the same inverse chart of $E$ and have the same image $(f(o),f(y))$. Reversing the orientation merely exchanges the two paths.

When the terminal vectors agree, the two lifts give a continuous map $V_o:C\to B_r(0)\subset T_{f(o)}M$ with $V_o(o)=0$. By uniqueness it is independent of the splitting point. On the disk obtained by collapsing $\{0\}\times C$ to a point, define the \emph{exponential cone}
\begin{equation}\label{eq:cone}
       T_o(t,y)=\exp_{f(o)}(tV_o(y)),\qquad 0\le t\le1,\ y\in C.
\end{equation}
Its boundary map is $f|_C$, and all its values lie in $U$ by \eqref{eq:exp}. Moving $o$ along $C$ and splitting at half length gives a homotopy of these cones fixed on the parametrized boundary.

\subsection{The homology class of a disk capped by its cone}\label{sec:fillable}
Even when the boundary has a closed lift, replacing the disk by its cone may change the homology class of the sphere. To measure the change, let $D\subset\Sigma$ be an oriented embedded closed disk with piecewise smooth boundary $C$ of length less than $2r$. If $C$ has a closed lift, glue $f|_D$ to the oppositely oriented cone $T_o$ along $C$. The resulting sphere in $U$ defines the class
\[
                    \delta(D)\in H_2(U;\R).
\]
We call $\delta(D)$ the \emph{difference class} of $D$. Moving the root gives a homotopy relative to the boundary, so the class is independent of $o$. Reversing the orientation changes its sign. We call $D$ \emph{fillable} if $C$ has a closed lift and $\delta(D)=0$.

For example, take $f$ to be the identity of the unit sphere, $U=S^2$, and $0<r<\pi$. A sufficiently small geodesic circle has a closed lift. Its small disk and the cone both lie in a contractible normal ball and hence give zero difference class. The complementary disk has the same boundary, but its difference class is nonzero: with orientations induced from the sphere, the two cones cancel and the two disks together represent $[S^2]$.

\subsection{Additivity under cutting a disk}\label{sec:cut}
A cut introduces two copies of the same arc with opposite orientations. The corresponding cone triangles cancel only if the two cones agree on that arc. We arrange this by lifting the entire graph formed by the cut and the original boundary from a single root.

\begin{lemma}\label{lem:glue}
Let a simple arc with distinct endpoints on $\partial D$ and interior in $\operatorname{int}D$ cut $D$ into two disks $D_1,D_2$. Suppose that $\partial D$, $\partial D_1$, and $\partial D_2$ are piecewise smooth and have length less than $2r$. If $D_1$ and $D_2$ are fillable, then $D$ is fillable.
\end{lemma}

\begin{proof}
The cut and the two original boundary arcs form a graph $\Gamma$ with three arcs joining the endpoints $p$ and $q$ of the cut. Label the arcs $\alpha_1,\alpha_2,\alpha_3$ so their lengths $L_i=\len_g(\alpha_i)$ satisfy $L_1\ge L_2\ge L_3$, regardless of which arc is the cut. Each pair forms one of the three boundary circles. In particular, $L_1+L_2<2r$, so $L_2<r$.

With root $p$, the longest arc might have length at least $r$. Instead, choose $o$ on $\alpha_1$ at arclength $t$ from $p$, where
\[
            \max\{0,L_1-r\}<t<\min\{L_1,r-L_2\}.
\]
The interval is nonempty because $L_1+L_2<2r$. The three routes from $o$ to $q$ go directly along $\alpha_1$, or back to $p$ and then along $\alpha_2$ or $\alpha_3$. Their lengths are, respectively,
\[
                 L_1-t,\qquad t+L_2,\qquad t+L_3,
\]
all strictly less than $r$ (Figure~\ref{fig:root}). Denote the three terminal vectors in $T_{f(o)}M$ by $V_1,V_2,V_3$.

\begin{figure}[htbp]
\centering
\begin{tikzpicture}[x=1cm,y=1cm,thick,line cap=round,font=\normalsize]
   \coordinate (p) at (0,0);
   \coordinate (q) at (6.4,0);
   \draw (p) .. controls (1.2,1.75) and (5.2,1.75) .. node[pos=.33] (o) {} node[pos=.65,above=2pt] {$\alpha_1$} (q);
   \draw (p) .. controls (1.45,-1.14) and (4.95,-1.14) .. node[pos=.60,below=2pt] {$\alpha_2$} (q);
   \draw (p) -- node[pos=.60,above=1pt] {$\alpha_3$} (q);
   \fill (o.center) circle (1.65pt) node[above=3pt] {$o$};
   \fill (p) circle (1.4pt) node[left=3pt] {$p$};
   \fill (q) circle (1.4pt) node[right=3pt] {$q$};
\end{tikzpicture}
\caption{The three routes from $o$ to $q$. Only the last two pass through $p$. Moving $o$ to $p$ tests the circle that omits the longest arc.}\label{fig:root}
\end{figure}
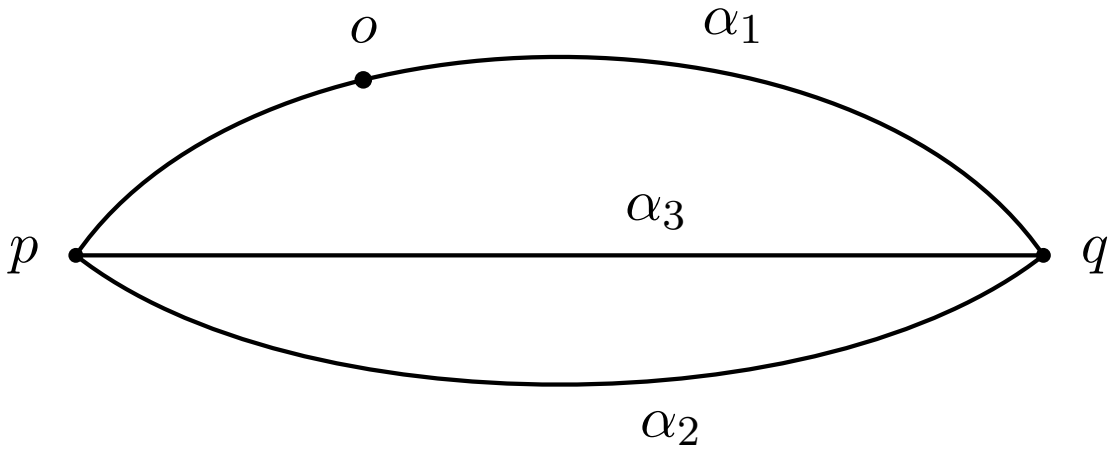

For $i=2,3$, the circle $\alpha_1\cup \alpha_i$ has a closed lift precisely when $V_1=V_i$. The root $o$ does not lie on the third circle $\alpha_2\cup \alpha_3$. Move $o$ back to $p$, retaining only the two routes through $p$. They shorten throughout the motion. Equality of their terminal vectors is open and closed along the motion by \eqref{eq:joint}. At $p$ it is the condition for a closed lift of $\alpha_2\cup \alpha_3$. Thus this third circle has a closed lift precisely when $V_2=V_3$. The direct route to $q$ may reach length $r$ during the motion, but we no longer use it.

Each of $\partial D_1$ and $\partial D_2$ gives one of the three pairwise equalities. Hence all three vectors agree. The lifts also agree on the common route from $o$ to $p$. They therefore give one lift of $\Gamma$ into $B_r(0)$. Radial contraction followed by $\exp_{f(o)}$ defines a map $T$ from the abstract cone on $\Gamma$ into $U$.

For each circle containing $o$, the restriction of $T$ is exactly the cone in \eqref{eq:cone}. For the third circle, let $o_s$ move from $o$ to $p$ along $\alpha_1$, with $o_0=o$ and $o_1=p$. Restrict the lifts of the two routes through $p$ to $\alpha_2$ and $\alpha_3$, respectively. They agree at $p$ by uniqueness on the common initial arc and at $q$ by the preceding open and closed argument. They thus give a continuous family of lifts $W_s$ on $\alpha_2\cup \alpha_3$ with $|W_s(y)|\le t+L_2<r$. On the fixed abstract cone over this circle, the formula
\[
       (s,[u,y])\longmapsto\exp_{f(o_s)}(uW_s(y)),\qquad 0\le s,u\le1,
\]
defines a homotopy in $U$ from the restriction of $T$ to the cone rooted at $p$. Indeed, at $u=0$ the value $f(o_s)$ is independent of $y$, and at $u=1$ the value is $f(y)$ for every $s$.

To compare the three difference classes, orient the pieces by $D$ and triangulate them compatibly with the graph, including $o$ among the vertices. Order the graph vertices once, putting orientation signs in the chain coefficients. For an ordered edge $[w,w']$ let $T[w,w']$ denote its cone triangle with the abstract apex first, and let $R_w$ denote the edge from that apex to $w$. The apex and $o$ are distinct vertices, although they have the same image. We have
\[
        \partial T[w,w']=f_\#[w,w']-R_{w'}+R_w .
\]
The radial terms cancel on a graph cycle $z$, giving $\partial Tz=f_\#z$. Choose compatible fundamental chains $d_i$ for $D_i$. The edges along the cut cancel in $\partial d_1+\partial d_2$, so $d=d_1+d_2$ is a fundamental chain for $D$. By linearity,
\[
 f_\#d-T(\partial d)=\sum_{i=1}^2\big(f_\#d_i-T(\partial d_i)\big).
\]
The homotopies just constructed identify the homology classes of the three cycles with the corresponding difference classes. Thus $\partial D$ has a closed lift and $\delta(D)=\delta(D_1)+\delta(D_2)=0$.
\end{proof}

\begin{remark}\label{rem:corners}
A transverse cut of a smooth disk produces two disks with corners of interior angle less than $\pi$. If a piece has perimeter strictly below $2r$, we may round its corners inward with arbitrarily small change of perimeter while preserving whether or not it is fillable.

Indeed, use defining functions for the incident arcs as coordinates and make a linear change so that the piece is locally $y\ge |x|$. Convolve $|x|$ with an even nonnegative smooth kernel of mass one supported in $[-t,t]$, obtained by dilation of a fixed kernel. The result is at least $|x|$, agrees with it outside $[-t,t]$, and has slope bounded by one. The change of length tends to zero. Linear interpolation on vertical intervals between the graph and a fixed upper edge identifies the disks continuously, including at $t=0$. The boundary parametrizations by normalized arclength vary continuously as well, since the modified arcs have length $O(t)$ at zero.

For small $t$ the perimeters stay below $2r$. Choose the root continuously and split at half length. By the open and closed argument of Section~\ref{sec:match}, the existence of a closed lift is unchanged. When such a lift exists, pull the cones back to a fixed cone using the boundary identifications. The resulting homotopy on a fixed sphere preserves the difference class. The rounding scale may depend on the disk.
\end{remark}

\section{Area and perimeter bounds for filling a disk by its cone}\label{sec:disks}

Under the assumptions of Section~\ref{sec:cones}, the perimeter bound below allows us to lift both halves of the boundary. The area bound ensures that the lifts join and that the resulting cone can replace the disk in a homology calculation.

\begin{proposition}\label{prop:disk}
Let $D\subset\Sigma$ be a smooth embedded closed disk. If
\begin{equation}\label{eq:disk}
      \len(\partial D)<2r,\qquad \area(D)<\frac{2r^2}{\pi},
\end{equation}
then $D$ is fillable.
\end{proposition}

The threshold $2r^2/\pi$ is the area of a round hemisphere with equator of length $2r$. By Lemma~\ref{lem:glue}, cutting a nonfillable disk leaves a nonfillable piece whenever both new perimeters are less than $2r$. A cut that shortens both perimeters, however, may remove arbitrarily little area from that piece.

We therefore first minimize area among nonfillable disks of perimeter less than $2r$, and then minimize the limiting perimeter along such sequences. A uniform shortening now contradicts the second choice even if the area lost tends to zero. This will leave enough room in the perimeter bound for a different cut that decreases the area uniformly.

\subsection{Boundary shortcuts and the area of a hemisphere}\label{sec:shortcut}

Let $D$ be a compact Riemannian disk with smooth boundary. For $p,q\in\partial D$ write $d_D(p,q)$ for the intrinsic path distance in $D$ and $d_{\partial D}(p,q)$ for the shorter boundary arclength. The largest saving in length available inside the disk is
\[
      e(D)=\max_{p,q\in\partial D}\big(d_{\partial D}(p,q)-d_D(p,q)\big).
\]
A \emph{chord} is a smooth embedded arc with distinct endpoints on the boundary, transverse there and otherwise in the interior.

On a round hemisphere $D$ with equator of length $L$, we have $\area(D)=L^2/(2\pi)$ and $e(D)=0$. The minimal filling property says that any disk with the same perimeter and no shortcut has at least this area. For a related use of shortcuts in partitioning a two-sphere, see Allais \cite[\S~2]{All}. Here we need a quantitative estimate for a given disk: a fixed deficit in area must force a fixed saving in perimeter, uniformly over disks with bounded perimeter.

\begin{lemma}\label{lem:shortcut}
If $D$ has area $A$ and perimeter $L$, then
\begin{equation}\label{eq:collar}
             A+\tfrac12 L\sqrt{L e(D)}\ \ge\ \frac{L^2}{2\pi}.
\end{equation}
If $L\le B$ and $L^2/(2\pi)-A\ge\eta>0$, some chord cuts $D$ into two disks each of perimeter less than $L-2\eta^2/B^3$.
\end{lemma}

\begin{proof}
Identify the boundary by arclength with the equator of the hemisphere of radius $L/(2\pi)$. On the hemisphere, boundary distances are the shorter equatorial arclengths and interior geodesic segments minimize. By Ivanov's minimal filling theorem \cite[arXiv v2, \S~1.1, Theorem~1]{Iv}, any smooth Riemannian disk whose boundary distances dominate those of the hemisphere has area at least $L^2/(2\pi)$. We use this one-sided comparison because smoothing the metric from above may increase boundary distances. For equal boundary distances, Gromov's argument \cite[p.~59]{GrFill} gives the same bound by applying Pu's inequality \cite{Pu} to the projective plane obtained by identifying antipodal boundary points.

The fixed boundary identification extends to a diffeomorphism of disks: after a reflection if necessary, interpolate an increasing lift of the angular map with the identity using a radial cutoff that vanishes near the center.

Set $e=e(D)$. If $e=0$, the comparison gives \eqref{eq:collar} directly. For $e>0$, attach a flat product collar of circumference $L$ and height $t=\sqrt{Le}/2$ by arclength to $\partial D$. We show that on the new outer circle no path through the enlarged disk shortens the circular distance. The area cost of the collar is then precisely the correction term $Lt$ in \eqref{eq:collar}.

Consider two points of the outer circle at circular distance $s\le L/2$. A rectifiable path missing the old disk has length at least $s$ by projection. Otherwise split it at the first and last contacts with $D$. Let $b_1,b_2$ be the lengths of the projections of the initial and final pieces onto the circle, and put $b=b_1+b_2$. Each piece traverses the full height of the collar. Applying the triangle inequality to horizontal speed and absolute vertical speed gives a total length of at least
\[
 \sqrt{b_1^2+t^2}+\sqrt{b_2^2+t^2}\ge\sqrt{b^2+4t^2}.
\]
The two contact points have circular distance at least $s-b$. The middle piece may revisit the collar. Retract the middle piece to $D$ by collapsing the collar normally onto the seam. This does not increase length, even for infinitely many crossings. Indeed, the retraction is locally Lipschitz in normal coordinates and is length nonincreasing on either side. Along an absolutely continuous path the normal coordinate has derivative zero almost everywhere on its zero set, so the same speed bound holds on the seam.

The retracted path has length at least $s-b-e$ by the definition of $e$. Thus the whole path has length at least
\begin{equation}\label{eq:crossing}
              \sqrt{b^2+Le}+\max\{0,s-b-e\}.
\end{equation}
If $b\ge s$, the first term suffices. Otherwise set $d=\min\{e,s-b\}$. Since $2b+d\le2s\le L$ and $d\le e$, we have
\[
     (b+d)^2-b^2=d(2b+d)\le Le.
\]
The two terms in \eqref{eq:crossing} are therefore at least $b+d$ and $s-b-d$, respectively, as required.

To apply Ivanov's theorem we must account for the seam. In normal coordinates across it, the enlarged metric $\bar g$ is continuous and positive definite but need not be smooth. To preserve the boundary distance comparison, we approximate it from above. Fix a smooth background metric $g_0$. Choose smooth symmetric tensors $g_j$ approximating $\bar g$ so that
\[
             -\delta_j g_0\le g_j-\bar g\le\delta_j g_0,
             \qquad \delta_j\downarrow0.
\]
The metrics $g_j+\delta_j g_0$ dominate $\bar g$, hence still satisfy the boundary distance comparison under the fixed identification. Their areas converge to $A+Lt$. Applying minimal filling to these smooth metrics and passing to the limit gives \eqref{eq:collar}.

Suppose now that $L^2/(2\pi)-A\ge\eta>0$ and $L\le B$. Then \eqref{eq:collar} gives
\[
            e\ge\frac{4\eta^2}{L^3}\ge\frac{4\eta^2}{B^3}.
\]
Choose $p,q$ realizing $e$ and put $s=d_{\partial D}(p,q)$, so that $d_D(p,q)=s-e$. We can join them by a chord of length $\ell<s-e/2$. To see this, start with a path of length less than $d_D(p,q)+e/8$. Push it inward by a short flow normal near the boundary and rejoin the endpoints by normal segments. This costs less than $e/8$ since the flow converges to the identity in $C^1$. Keeping short terminal pieces fixed, approximate the interior by a piecewise smooth path in general position with finitely many transverse crossings, at cost less than $e/8$. Subdivide at the crossings, retain a simple edge path in the resulting finite graph, and smooth its interior corners at cost less than $e/8$. Erasing loops never increases length.

The boundary arcs have lengths $s$ and $L-s$, with $s\le L-s$. Hence even the larger new perimeter satisfies
\[
            L-s+\ell<L-e/2\le L-2\eta^2/B^3.\qedhere
\]
\end{proof}

\subsection{Short chords cutting off a definite area}\label{sec:bite}
The previous lemma gives a decrease in perimeter but no lower bound for the area of either piece. On the fixed sphere $\Sigma$, a lower area bound and an upper perimeter bound guarantee an interior ball of fixed radius tangent to the boundary at just one point. Perturbing the circle near the point of tangency gives a short chord that separates two pieces of uniformly positive area.

\begin{lemma}\label{lem:bite}
Fix $A,B,\ell>0$ and a Riemannian two-sphere $\Sigma$. There is an $m>0$ such that every smooth embedded closed disk $D\subset\Sigma$ of area at least $A$ and perimeter at most $B$ admits a chord of length less than $\ell$ cutting off a disk of area between $m$ and $A/2$.
\end{lemma}

\begin{proof}
All distances and balls in this proof are taken in $\Sigma$. By compactness, for all sufficiently small $t$ the balls are normal disks and there are uniform constants $c_1,C_1>0$ such that
\[
     c_1t^2\le\area(B_t(x))\le C_1t^2,\qquad \len(\partial B_t(x))\le C_1t.
\]
Divide $\partial D$ into $\lceil\len(\partial D)/s\rceil$ equal arcs. Each has length at most $s$, so the $s$-neighborhood of $\partial D$ is covered by at most $B/s+1$ balls of radius $2s$ centered at the division points. Choose $s$ in the above range, with $2s$ also in that range, so small that
\[
                   4C_1s^2(B/s+1)<A.
\]
This neighborhood cannot cover $D$. Thus some $x\in D$ has $d=\dist(x,\partial D)\ge s$.

Fix $0<\rho<s/2$ such that $C_1\rho<\ell/2$ and $C_1\rho^2<A/4$. Let $\gamma:[0,d]\to\Sigma$ be a unit speed minimizing geodesic from a closest boundary point $z$ to $x$, and set $y=\gamma(\rho)$. Except for $z$ the geodesic lies in the interior of $D$, since a later boundary intersection would be closer to $x$. The triangle inequality gives $\dist(y,\partial D)=\rho$. In fact,
\begin{equation}\label{eq:tangent}
       \overline B_\rho(y)\subset D,\qquad
       \overline B_\rho(y)\cap\partial D=\{z\}.
\end{equation}
If $w\in\partial D$ were another point at distance $\rho$ from $y$, following $\gamma$ backwards from $x$ to $y$ and then a minimizing geodesic to $w$ would give a path of length $d$. It would minimize and hence have no corner at $y$. Uniqueness for the geodesic initial value problem forces $w=z$.

To obtain a chord, we perturb the circle near its point of contact with the boundary. Choose coordinates near $z=(0,0)$ in which $D$ is given by $Y\ge0$ and the ball lies above its lower boundary $Y=u(X)$. By \eqref{eq:tangent}, $u(0)=u'(0)=0$ and $u(X)>0$ for $X\ne0$. Choose a smooth cutoff $0\le\chi\le1$ equal to zero on $[-2/3,2/3]$ and one outside $(-1,1)$. For small $\theta>0$ replace the lower graph by
\[
     u_\theta(X)=\chi(X/\theta)u(X)
           +(1-\chi(X/\theta))(X^2-\theta^2/4).
\]
Both functions being interpolated are positive on the transition region. The modified circle therefore meets $\partial D$ exactly at $X=\pm\theta/2$, transversely. Its long arc in $D$ is a chord. The region it cuts off is the original ball with lower graph replaced by $\max\{0,u_\theta\}$. This region is a disk: interpolate linearly on vertical intervals up to a fixed upper edge of the coordinate rectangle and use the identity outside it.

For each fixed $D$ the graphs on $|X|\le\theta$ have height $O(\theta^2)$ and slope $O(\theta)$. The chord length tends to the circumference of the ball, which is less than $\ell/2$, and the area cut off tends to the area of the ball, which is less than $A/4$. Take $\theta$ small enough that the length is less than $\ell$, the area is below $A/2$, and the change is disjoint from $\overline B_{\rho/2}(y)$. The retained ball gives the lower bound $m=c_1\rho^2/4$. Only $\theta$, not $\rho$ or $m$, depends on the individual disk.
\end{proof}

\subsection{Area and perimeter of nonfillable disks}\label{sec:comparison}

\begin{proof}[Proof of Proposition~\ref{prop:disk}]
Suppose that some disk satisfying \eqref{eq:disk} is not fillable. Let $\mathcal D$ be the family of all smooth embedded closed disks in $\Sigma$ that are not fillable and have perimeter less than $2r$. Set
\[
       A_* = \inf_{D\in\mathcal D}\area(D).
\]
Our counterexample gives $A_*<2r^2/\pi$. To minimize perimeter as the area tends to $A_*$, set
\[
 L_* = \lim_{t\downarrow0}\inf\{\len(\partial D):
                 D\in\mathcal D,\ \area(D)<A_*+t\}.
\]
The inner infima increase as $t\downarrow0$ and are bounded above by $2r$. Taking $t=1/j$ and approximating each infimum within $1/j$, choose $D_j\in\mathcal D$ such that
\[
   A_j:=\area(D_j)\longrightarrow A_*,\qquad
   L_j:=\len(\partial D_j)\longrightarrow L_*.
\]
For any other sequence $E_j\in\mathcal D$ with $\area(E_j)\to A_*$ we have
\begin{equation}\label{eq:liminf}
                \liminf_{j\to\infty}\len(\partial E_j)\ge L_*.
\end{equation}
Indeed, for each fixed $t>0$ the disks $E_j$ eventually belong to the family in the inner infimum. We do not need a limiting disk.

The choice of $L_*$ forces a strict margin below the perimeter threshold for gluing:
\begin{equation}\label{eq:slack}
            L_*\le\sqrt{2\pi A_*}<2r.
\end{equation}
Indeed, if $L_*>\sqrt{2\pi A_*}$, then $L_j^2/(2\pi)-A_j\ge\eta$ for some $\eta>0$ and all large $j$. Lemma~\ref{lem:shortcut} with $B=2r$ gives a chord for which both new perimeters are less than $L_j-\delta$, where $\delta=\eta^2/(4r^3)$ is independent of $j$. At least one piece is not fillable by Lemma~\ref{lem:glue}. Round its corners inward, changing the perimeter by less than $\delta/2$ as in Remark~\ref{rem:corners}. The resulting disk $E_j$ belongs to $\mathcal D$ and satisfies
\[
    A_*\le\area(E_j)\le A_j,\qquad
    \len(\partial E_j)<L_j-\delta/2.
\]
This contradicts \eqref{eq:liminf}. The strict inequality in \eqref{eq:slack} follows from $A_*<2r^2/\pi$.

Suppose first that $A_*=0$. Then $L_j\to0$ by \eqref{eq:slack}. Choose $o_j\in\partial D_j$. The boundary lies in the intrinsic ball $B_{L_j}(o_j)$ of $\Sigma$, which for large $j$ is a normal disk. Its complement is connected and has area tending to $\area(\Sigma)$. Since it misses $\partial D_j$ and $A_j\to0$, it lies on the side opposite $D_j$. Thus $D_j$ itself lies in $B_{L_j}(o_j)$.

Compactness of $f(\Sigma)$ gives a common positive normal radius $\rho<r$ at its points with the corresponding ambient balls contained in $U$. For large $j$, $L_j<\rho$. Since $f$ is length nonincreasing, $f(D_j)\subset B_\rho(f(o_j))$. The two boundary lifts from $o_j$ have norm less than $\rho$ by the Gauss lemma, so their terminal vectors lie in the same injectivity ball and agree. The cone and the image disk are both in the contractible ball $B_\rho(f(o_j))$. Thus $D_j$ is fillable, a contradiction.

If $A_*>0$, the strict inequality in \eqref{eq:slack} allows us to choose $0<\ell<2r-L_*$, so that $L_j+\ell<2r$ for all large $j$. Lemma~\ref{lem:bite} with $A=A_*$ and $B=2r$ gives a chord of length less than $\ell$. Both new perimeters are less than $2r$. The piece cut off has area in $[m,A_*/2]$; the other piece has area at most $A_j-m<A_*$ for large $j$, since $m>0$ is independent of $j$ and $A_j\to A_*$. Both pieces therefore have area less than $A_*$. By Lemma~\ref{lem:glue} one of them is not fillable. Rounding it inward while keeping its perimeter below $2r$ gives a disk in $\mathcal D$ of area less than $A_*$, a contradiction.
\end{proof}

\section{The two-sphere inequality and its equality case}\label{sec:combine}

The two disks bounded by a separating curve induce opposite orientations on it. Their common cone therefore cancels in homology, giving \eqref{eq:separator} without any spectral assumption.

\begin{proposition}\label{prop:separator}
Let $f:\Sigma\to M$ be a smooth length nonincreasing map from a Riemannian two-sphere into a complete manifold. Let $U\supset f(\Sigma)$ be open and suppose $f_*[\Sigma]\ne0$ in $H_2(U;\R)$. Fix $r>0$ such that \eqref{eq:exp} holds for every $x\in f(\Sigma)$. If a smooth simple closed curve $C$ divides $\Sigma$ into disks $D_1,D_2$ of areas $A_1,A_2$, respectively, then
\[
   2r\le\max\big\{\len_g(C),\sqrt{2\pi A_1},\sqrt{2\pi A_2}\big\}.
\]
\end{proposition}

\begin{proof}
Orient $D_1,D_2$ by $\Sigma$. If the inequality failed, then $\len_g(C)<2r$ and $A_i<2r^2/\pi$ for $i=1,2$. Both disks would be fillable by Proposition~\ref{prop:disk}. Choose the same root and splitting point on $C$ for both disks. Their boundary orientations are opposite, so the common cone cancels in the sum of the difference classes. Hence
\[
            f_*[\Sigma]=\delta(D_1)+\delta(D_2)=0.
\]
This contradicts the homology assumption.
\end{proof}

\begin{proof}[Proof of the inequality in Theorem~\ref{thm:spectral}]
Set $\lambda=\lambda_\Sigma(3)$. Choose the circle in Proposition~\ref{prop:curve} for $b=3$, so $P_b=1$. Its length is at most $2\pi/\sqrt\lambda$, and the two disks have areas $A_i\le 2\pi/\lambda$. Proposition~\ref{prop:separator} now gives
\[
 2r\le\max\big\{\len_g(C),\sqrt{2\pi A_1},\sqrt{2\pi A_2}\big\}
    \le \frac{2\pi}{\sqrt\lambda}.\qedhere
\]
\end{proof}

\subsection{Equality at the critical length}
When $\lambda=\pi^2/r^2$, the circle from Proposition~\ref{prop:curve} has length at most $2r$, and both areas are at most $2r^2/\pi$. To force the eigenfunction to be constant on at least one disk, we need to know that one of the area bounds is attained. The difficulty is the case of length exactly $2r$: a half-circle can reach the boundary of the tangent ball, where \eqref{eq:exp} gives no information.

\begin{lemma}\label{lem:critical}

Under the hypotheses of Proposition~\ref{prop:separator}, put $A_0=2r^2/\pi$ and $L=\len_g(C)$. Then
\[
 \max\{A_1,A_2\}\le A_0\ \Longrightarrow\ L\ge 2r,\qquad
 \max\{A_1,A_2\}< A_0\ \Longrightarrow\ L> 2r.
\]
\end{lemma}

\begin{proof}
If $L<2r$, the conclusion of Proposition~\ref{prop:disk} extends to a disk of area exactly $A_0$. Indeed, move the boundary a small distance inward in a smooth collar. The smaller disks have perimeter less than $2r$ and area less than $A_0$. The existence of a closed lift and the vanishing of the difference class persist up to the original disk by the isotopy argument of Remark~\ref{rem:corners}. Thus if both areas are at most $A_0$, the two cones cancel, a contradiction.

Suppose now that $L=2r$ and both areas are strictly less than $A_0$. Call $o\in C$ \emph{admissible} if there is a continuous lift $V_o$ of $f|_C$ through $\exp_{f(o)}$ on all of $C$ with $V_o(o)=0$ and $|V_o|<r$. Such a lift is unique by \eqref{eq:exp} and defines a cone in $U$ by \eqref{eq:cone}.

Each disk $D_i$ supplies an admissible root. Indeed, since $A_i<L^2/(2\pi)$, Lemma~\ref{lem:shortcut} cuts $D_i$ along a chord from $p_i$ to $q_i$ into two pieces of perimeter strictly less than $2r$. Both are fillable by inward rounding, Proposition~\ref{prop:disk} and Remark~\ref{rem:corners}. Root both boundary lifts at $p_i$. They agree along the chord by uniqueness, hence also at $q_i$. Their restrictions to the two remaining arcs give a single lift on $C$ in the open tangent ball. Although $C$ itself has length $2r$, we now have a common lift on the two pieces. The chain identity in the proof of Lemma~\ref{lem:glue} therefore applies directly: the cone triangles along the chord cancel. Thus $f|_{D_i}$ capped by the opposite cone at $p_i$ represents zero. The roots $p_1,p_2$ need not coincide.

We show that every root is admissible. The set of admissible roots is open: parametrize one full turn by arclength from the moving root and continue an existing lift by finitely many inverse charts of \eqref{eq:joint}. Its compact image has positive margin from radius $r$. For nearby roots the terminal vector must again be zero, since it is close to zero and has the same exponential image as zero. This also gives continuous dependence on the root.

For closedness, first observe that $f|_C$, parametrized by $g$-arclength, cannot be a unit speed geodesic. Otherwise the lift out of $p_1$ would be radial up to time $r$, contradicting $|V_{p_1}|<r$ at the opposite point. For any root $o$, at least one of the two half-circles starting there therefore fails to map to a unit speed geodesic, since $f|_C$ is smooth. Along that half-circle the lift $V(s)$ exists for $0\le s<r$ and satisfies $|V(s_0)|<s_0$ for some $s_0<r$. Indeed, if $|V(s)|=s$ throughout, the Gauss lemma and the speed bound force the angular part of $V'(s)$ to vanish for $s>0$: its image is orthogonal to the unit radial velocity and the differential is nonsingular there.

Let admissible roots $o_j$ tend to $o$. Continuity up to $s_0$ and the radial speed bound give, for some $\delta>0$ and all large $j$,
\[
 |V_{o_j}(y_j)|\le |V_{o_j}(\alpha_j(s_0))|+r-s_0\le r-\delta,
\]
where $\alpha_j$ is the corresponding unit speed half-circle and $y_j$ is the point opposite $o_j$. Both halves end at the same vector $V_{o_j}(y_j)$. On either half, at arclength $s$ from $o_j$, the norm is at most $\min\{s,2r-\delta-s\}\le r-\delta/2$, by applying the radial bound from both ends. This estimate uses equality of the two terminal vectors for $o_j$, not invertibility at a vector of norm $r$. Consequently the entire lifts stay in a compact subset of $TM$ on which \eqref{eq:joint} is locally invertible: restrict to base points and exponential images in $f(\Sigma)$ and norms at most $r-\delta/2$. The inverses of the differentials are uniformly bounded there. Thus the lifts are equicontinuous in a local trivialization and a subsequence converges uniformly to a closed lift based at $o$ with norm less than $r$. This proves closedness.

Connectedness of $C$ now gives a homotopy of the two cones relative to the parametrized boundary by moving the root from $p_1$ to $p_2$. The two zero classes constructed above then add to $f_*[\Sigma]$, a contradiction.
\end{proof}

\begin{proof}[Proof of the equality statement in Theorem~\ref{thm:spectral}]
Suppose $\lambda:=\lambda_\Sigma(3)=\pi^2/r^2$. Take the circle used in the proof of the inequality, an $h$-geodesic for $h=e^{2v}g$ with $v=3\log w$ as in Proposition~\ref{prop:curve}. Its length $L$ is at most $2r$, and for each side
\[
       2\pi=\lambda A_i+\tfrac13\int_{D_i}|dv|_g^2\dd A_g.
\]
Lemma~\ref{lem:critical} gives $L=2r$ and, after relabeling, $A_1=2\pi/\lambda$. Thus $v$ is constant on $D_1$, so $K_g=\lambda$ there by \eqref{eq:conformal}. Since $dv=0$ also on $C$, the connections of $h$ and $g$ agree along $C$, which is therefore a $g$-geodesic. If $A_2<2\pi/\lambda$, move $C$ normally into $D_1$ with initial speed one. The first derivative of length is zero and the second derivative is $-\int_C K_g\dd s=-\lambda L<0$. For a small positive displacement both areas are then less than $2\pi/\lambda$ and the length is less than $2r$, contradicting Proposition~\ref{prop:separator}. Hence both areas equal $2\pi/\lambda$ and $v$ is constant on the entire sphere. In particular $K_g\equiv\lambda$.

It remains to recover the map. Fix $x\in\Sigma$ and denote its round antipode by $x^*$. Lifting along the unique minimizing meridians from $x$ defines a continuous lift $V:\Sigma\setminus\{x^*\}\to B_r(0)$ through $\exp_{f(x)}$, with $V(x)=0$. We claim that $|V(y)|=d_g(x,y)$ everywhere on this punctured sphere. Otherwise a strict radial deficit on one meridian persists to its end by the radial speed bound. The lift along this meridian therefore extends to a vector of norm strictly less than $r$ over $f(x^*)$, by the continuation argument of Section~\ref{sec:cones}.

Take an inverse branch at that vector with values in $B_r(0)$. On a sufficiently small punctured disk about $x^*$ the branch composed with $f$ and the lift $V$ are both defined. Their coincidence set is nonempty by the chosen meridian, closed by continuity and open by local invertibility. The punctured disk is connected, so $V$ extends across $x^*$. Radial contraction would then contract $f$ in $U$ by \eqref{eq:exp}, contrary to $f_*[\Sigma]\ne0$. This proves the claim.

Equality in the radial speed bound now shows, as in the proof of Lemma~\ref{lem:critical}, that each unit speed meridian maps to a unit speed ambient geodesic. Since $x$ was arbitrary, $df$ preserves every unit vector's length and the second fundamental form vanishes by polarization.
\end{proof}

\subsection{An area bound independent of the spectral coefficient}
As $b\uparrow4$, the factor $P_b$ diverges, but the constant test function still controls the total area. To use this information in \eqref{eq:separator}, we adapt the partition argument of Allais \cite[\S~2]{All}, using Lemma~\ref{lem:shortcut} in place of an exact minimizer.

\begin{proposition}\label{prop:uniform}
Under the hypotheses of Proposition~\ref{prop:separator}, let $A=\area_g(\Sigma)$. Then
\begin{equation}\label{eq:areauniform}
                    r^2\le \frac{3\pi}8 A.
\end{equation}
In particular, if $0<b<4$ and $\lambda=\lambda_\Sigma(b)>0$, then
\begin{equation}\label{eq:combined}
             r^2\lambda\le\pi^2\min\{P_b,3/2\}.
\end{equation}
\end{proposition}

\begin{proof}
Fix $0<\alpha<1/4$ and let $L_\alpha$ be the infimum of lengths of smooth simple closed curves both of whose sides have area at least $\alpha A$. The family is nonempty by sweeping out the sphere by latitude circles after a diffeomorphism. We claim that
\[
                     L_\alpha^2\le2\pi(1-\alpha)A.
\]
Otherwise, take a sequence of such curves with lengths $L_j\to L_\alpha$. The larger disk $D_j$ has area between $A/2$ and $(1-\alpha)A$. Hence $L_j^2/(2\pi)-\area(D_j)$ has a uniform positive lower bound, and $L_j$ is bounded. Lemma~\ref{lem:shortcut} cuts $D_j$ into two disks whose perimeters are both less than $L_j-\delta$ for a fixed $\delta>0$. The larger new disk has area at least $A/4>\alpha A$ and at most $(1-\alpha)A$. Round its corners inward, losing less than $(1/4-\alpha)A$ in area and changing its perimeter by less than $\delta/2$. This gives an admissible curve shorter than $L_\alpha$ for large $j$, a contradiction.

Proposition~\ref{prop:separator} applied to a minimizing sequence now gives $4r^2\le\max\{L_\alpha^2,2\pi(1-\alpha)A\}=2\pi(1-\alpha)A$. Letting $\alpha\uparrow1/4$ proves \eqref{eq:areauniform}. The constant test function and Gauss--Bonnet give $\lambda A\le4\pi$, so that $r^2\lambda\le3\pi^2/2$. Independently, the circle in the first part of Proposition~\ref{prop:curve} gives $4r^2\le 4\pi^2P_b/\lambda$ by Proposition~\ref{prop:separator}, since $P_b\ge1$. Taking the better estimate proves \eqref{eq:combined}.
\end{proof}

\section{From the Dirichlet spectrum of an annulus to a two-sphere}\label{sec:ambient}

We now construct a sphere to which the preceding estimates apply. Fix $0<a<6$ and write $b=b_a$ and $\kappa=\kappa_a$ as in \eqref{eq:constants}. The lower bound for $\lambda_\Sigma(b)$ comes from stability for a weighted area functional. On an annulus we need to allow nonzero weighted mean curvature to keep the surface away from the boundary. On a closed manifold we will need the equality conditions in the same calculation, so we retain all the square terms.

\subsection{Weighted mean curvature and the surface operator}

Let $u$ be a positive smooth function on a region in a Riemannian three-manifold $(M,g)$. Set
\[
 \phi=\tfrac a2\log u,\qquad
 \frac{L_a u}{u}=\Scal_M-2\Delta\phi-\tfrac4a|\nabla\phi|^2.
\]
On a closed, two-sided immersed surface $\Sigma$ in this region, choose a unit normal $\nu$ and set $A(X,Y)=\langle\nabla_X\nu,Y\rangle$, $H=\diver_\Sigma\nu$ and $A^\circ=A-\tfrac12 H g_\Sigma$. With density $e^\phi$, the \emph{weighted mean curvature} and the \emph{weighted area} are given by
\[
 q=\nu(\phi),\qquad H_\phi=H+q,\qquad
 \area_\phi(\Sigma)=\int_\Sigma e^\phi\dd A.
\]
For a normal variation with speed $\rho$, the first variation of $\area_\phi$ is $\int_\Sigma H_\phi\rho e^\phi\dd A$, and the derivative of $H_\phi$ is
\[
 J_\phi\rho=-\Delta_\Sigma\rho
 -\langle\nabla_\Sigma\phi,\nabla_\Sigma\rho\rangle
 -\big(\Ric_M(\nu,\nu)+|A|^2-\nabla^2\phi(\nu,\nu)\big)\rho.
\]
Indeed, $\dot\nu=-\nabla_\Sigma\rho$ accounts for the drift term. The operator $J_\phi$ is self-adjoint with respect to $e^\phi\dd A$.

To pass from $J_\phi$ to an operator without drift, we combine the density with a positive normal speed $\rho$ on $\Sigma$. Set
\[
 p=\log\rho,\qquad W=e^{(\phi+p)/b},\qquad
 X=\nabla_\Sigma p,\qquad Y=\nabla_\Sigma\phi.
\]
The choice $1/b=1-a/8$ makes the tangential gradient terms a single square. More precisely,
\begin{equation}\label{eq:descent}
\begin{aligned}
 \frac{(-b\Delta_\Sigma+K_\Sigma)W}{W}
 &=\frac{L_a u}{2u}+\frac{J_\phi\rho}{\rho}
   +\frac a8\left|X+\left(1-\frac4a\right)Y\right|^2\\
 &\quad+\frac12|A^\circ|^2+\frac{8-a}{4a}
          \left(q-\frac a{8-a}H_\phi\right)^2+\kappa H_\phi^2.
\end{aligned}
\end{equation}
To check this, use the Gauss equation and the normal Hessian identity
\[
 \begin{aligned}
 2(\Ric_M(\nu,\nu)+|A|^2)&=\Scal_M-2K_\Sigma+H^2+|A|^2,\\
 \nabla^2\phi(\nu,\nu)&=\Delta\phi-\Delta_\Sigma\phi-Hq.
 \end{aligned}
\]
Subtract $L_a u/(2u)+J_\phi\rho/\rho$ from the left side of \eqref{eq:descent} and use $-b\Delta_\Sigma W/W=-\Delta_\Sigma(\phi+p)-|X+Y|^2/b$. The tangential and normal terms, apart from $|A^\circ|^2/2$, are respectively
\[
\begin{aligned}
 |X|^2+\langle X,Y\rangle+\frac2a|Y|^2-\frac1b|X+Y|^2
  &=\frac a8\left|X+\left(1-\frac4a\right)Y\right|^2,\\
 \frac34 H^2+Hq+\frac2a q^2
  &=\frac{8-a}{4a}\left(q-\frac{a}{8-a}H_\phi\right)^2+\kappa H_\phi^2.
\end{aligned}
\]
The first identity uses $1/b=1-a/8$, and the second uses $H=H_\phi-q$. For the relation between the two spectral coefficients compare \cite[Lemma~2.6 and \S~2.3, Case~II]{CS}, where $\gamma=a/2$. At $a=16/3$ we have $b=3$ and $\kappa=1/4$. It is the positivity of $\kappa$, rather than the condition $b\le3$, that is needed to absorb the gradient of the prescribed weighted mean curvature below.

If $W>0$ on a connected closed surface and $(-b\Delta_\Sigma+K_\Sigma)W\ge cW$, integration against a positive first eigenfunction gives $\lambda_\Sigma(b)\ge c$. Equality of the eigenvalue with $c$ implies pointwise equality everywhere.

\subsection{A homologically nontrivial sphere in an annulus}
For a nonempty compact set $K\subset M$ put $d_K(x)=\dist(x,K)$ and
\[
         \mathcal A_{s,t}(K)=\{x\in M:s<d_K(x)<t\},\qquad 0<s<t.
\]
The coefficient $2/\kappa_a$ in the width term also occurs in the spectral torical band inequality of Hirsch, Kazaras, Khuri, and Zhang \cite[arXiv v2, Theorem~1.2]{HKKZ}, with $c=1/a$ and $\Lambda_c=\lambda_a^D/a$. For the weighted $\mu$-bubble argument of Chai and Sun \cite[arXiv v2, Theorem~1.4]{CSB} the corresponding parameters are $\gamma=a/2$ and $\Lambda=\lambda_a^D/2$.

Here the annulus need not be torical. We use the sphere that arises in the argument, keeping both its homology class and its intrinsic spectral bound. The construction adapts \cite[Lemma~2.4]{GL} and \cite[Proposition~3.1]{RL}. It requires neither smooth distance spheres nor a spectral bound inside $\{d_K\le s\}$.

\begin{lemma}\label{lem:far}
Let $M$ be an oriented open three-manifold, $o\in K$, $0<a<6$ and $\Omega=\mathcal A_{s,t}(K)$. If
\begin{equation}\label{eq:bandhyp}
 0<\beta<\frac{\lambda_a^D(\Omega)}2-\frac{\pi^2}{\kappa(t-s)^2},
\end{equation}
then there is a smooth embedded two-sphere $\Sigma\subset\Omega$ with
\begin{equation}\label{eq:specfar}
 [\Sigma]\ne0\ \text{in } H_2(M\setminus\{o\};\R),\qquad
 \lambda_\Sigma(b)>\beta.
\end{equation}
\end{lemma}

\begin{proof}
We first replace the annulus by a smooth band. The strict inequality in \eqref{eq:bandhyp} allows a small loss in width. Since $M$ is complete and $K$ is compact, $d_K$ is proper and $1$-Lipschitz. For sufficiently small $\delta>0$ choose a smooth proper function $F$ with $|F-d_K|<\delta$ and $|\nabla F|\le1+\delta$ by \cite{AFLR} (use approximation tolerance $\delta/2$). Take regular values $s+\delta<s_-<s+2\delta$ and $t-2\delta<s_+<t-\delta$. By \eqref{eq:bandhyp} we may arrange that $D=s_+-s_->0$ and
\begin{equation}\label{eq:strictband}
 \frac{\lambda_a^D(\Omega)}2-
        \frac{(1+\delta)^2\pi^2}{\kappa D^2}>\beta,
\end{equation}
since $D\to t-s$ as $\delta\downarrow0$. The band $\mathcal B=\{s_-\le F\le s_+\}$ is compactly contained in $\Omega$, and $K$ lies in the interior of $\{F\le s_-\}$. On each component of a slightly larger smooth relatively compact open neighborhood of $\mathcal B$ in $\Omega$, take a positive first Dirichlet eigenfunction $u$ of $L_a$. By domain monotonicity $L_a u\ge\lambda_a^D(\Omega)u$ on $\mathcal B$. In particular the density $e^\phi=u^{a/2}$ is smooth and strictly positive up to the band faces.

On a surface of prescribed weighted mean curvature $\mu$, stability will give a positive $\rho$ with $J_\phi\rho/\rho\ge\nu(\mu)\ge-|\nabla\mu|$. We therefore choose $\mu$ to diverge at the two faces while keeping $\kappa\mu^2-|\nabla\mu|$ bounded below. Put $m=(s_-+s_+)/2$ and set
\[
  \mu=-\frac{(1+\delta)\pi}{\kappa D}
                 \tan\frac{\pi(F-m)}D\qquad\text{on }\mathcal B^\circ.
\]
By $|\nabla F|\le1+\delta$ and $\sec^2 z-\tan^2 z=1$,
\begin{equation}\label{eq:band}
     \kappa\mu^2-|\nabla\mu|
        \ge-\frac{(1+\delta)^2\pi^2}{\kappa D^2}.
\end{equation}
On each component $E$ of $\mathcal B$ meeting both levels, choose a smooth reference region $E_0\subset E$ containing a collar of the lower level and disjoint from a collar of the upper level. Minimize
\[
 \int_{\partial^*\mathcal E\cap E^\circ} e^\phi\dd A
 -\int_{E^\circ}(\chi_{\mathcal E}-\chi_{E_0})\mu e^\phi\dd V
\]
among sets $\mathcal E$ of finite perimeter agreeing with $E_0$ outside a compact subset of the interior of the component. Since $\mu$ tends to $+\infty$ at the lower level and to $-\infty$ at the upper level, the weighted $\mu$-bubble existence theorem \cite[arXiv v4, Proposition~12]{ChL} applies with the lower level as $\partial_+E$ and the upper level as $\partial_-E$. We take the smooth representative of the minimizer, which agrees with $E_0$ near both levels. On components meeting only the lower level take the whole component, and on those meeting only the upper level take the empty set. A component without boundary would be both open and closed in $M$, yet compact.

To identify the homology class, adjoin $\{F\le s_-\}$ to these regions and take the closure. The resulting compact region contains $o$ in its interior, and its oriented boundary $S$ lies in $\mathcal B^\circ$. Its relative fundamental class maps to the local orientation class in $H_3(M,M\setminus\{o\};\R)$. Since $H_3(M;\R)=0$, the boundary map into $H_2(M\setminus\{o\};\R)$ is injective. Hence $[S]\ne0$, and some connected component $\Sigma$ represents a nonzero class. It is two-sided and orientable.

With the outward unit normal, stationarity gives $H_\phi=\mu$ on $\Sigma$. Differentiating $H_\phi-\mu$ along a variation supported near this component gives
\[
 \int_\Sigma \eta\big(J_\phi\eta-\nu(\mu)\eta\big)e^\phi\dd A\ge0
          \qquad (\eta\in C^\infty(\Sigma)).
\]
Take a positive first eigenfunction $\rho$ of $J_\phi-\nu(\mu)$ in the measure $e^\phi\dd A$. Stability gives $J_\phi\rho/\rho\ge\nu(\mu)$. Since $\nu(\mu)\ge-|\nabla\mu|$, the choice of $\mu$ in \eqref{eq:band} now gives, by \eqref{eq:descent},
\[
\begin{aligned}
 \frac{(-b\Delta_\Sigma+K_\Sigma)W}{W}
 &\ge\frac{\lambda_a^D(\Omega)}2+\nu(\mu)+\kappa\mu^2\\
 &\ge\frac{\lambda_a^D(\Omega)}2-
            \frac{(1+\delta)^2\pi^2}{\kappa D^2}>\beta.
\end{aligned}
\]
The last inequality is \eqref{eq:strictband}. The positive supersolution comparison gives the eigenvalue bound in \eqref{eq:specfar}. The constant test function and Gauss--Bonnet now give $2\pi\chi(\Sigma)>\beta\area(\Sigma)>0$, so $\Sigma$ is a two-sphere.
\end{proof}

\begin{remark}
For the spheres in Section~\ref{sec:mainest}, assume $M$ oriented and take $a=16/3$, $K=\{o\}$ and $0<\eps<\sigma/2$. Since $\Lambda_{16/3,\infty}\ge\sigma$, we may choose $s$ so large that $\lambda_{16/3}^D(M\setminus\overline B_s(o))\ge\sigma-\eps$. Taking $t-s$ large enough that $\pi^2/(\kappa(t-s)^2)<\eps/2$ gives \eqref{eq:bandhyp} with $\beta=\sigma/2-\eps$ by domain monotonicity.
\end{remark}

\section{Localization and sharpness of the radius bounds}\label{sec:examples}

\subsection{Conjugate segments with endpoints in an annulus}
Every point of a segment of length less than $r$ lies within $r/2$ of one endpoint, even if the segment is not minimizing. This observation keeps the segments away from the point removed in Lemma~\ref{lem:far} and accounts for the width $R-r$ in Theorem~\ref{thm:local}.

\begin{proposition}\label{prop:annulus}

Let $M$ be an open three-manifold, $K\subset M$ nonempty and compact, $0<a<6$, $0<r\le 2s$ and $s<t$. Put $\Omega=\mathcal A_{s,t}(K)$. If there is no nonconstant geodesic segment of length less than $r$ with conjugate endpoints both in $\Omega$, then
\begin{equation}\label{eq:annulus}
   \lambda_a^D(\Omega)\le\frac{2 C_a\pi^2}{r^2}
                          +\frac{2\pi^2}{\kappa_a(t-s)^2}.
\end{equation}
Only the endpoints are required to lie in $\Omega$.
\end{proposition}

\begin{proof}
Suppose first that $M$ is oriented and that \eqref{eq:annulus} fails. Fix $o\in K$. With $b=b_a$ and $\kappa=\kappa_a$, Lemma~\ref{lem:far} applies with $\beta=C_a\pi^2/r^2$. It gives a sphere $\Sigma\subset\Omega$ with $\lambda_\Sigma(b)>\beta$ and nonzero class in $H_2(M\setminus\{o\};\R)$. We check \eqref{eq:exp} for the inclusion with $U=M\setminus\{o\}$. If $\eta$ is a geodesic segment of length $L<r$ from $x\in\Sigma$ to $y\in\Sigma$, then every point $z$ on $\eta$ satisfies
\begin{equation}\label{eq:halfcost}
 \min\{d(z,x),d(z,y)\}\le L/2<r/2,
 \qquad s-r/2<d_K(z)<t+r/2.
\end{equation}
Thus $\eta$ avoids $K$. The differential of the exponential map at the vector $V\in T_xM$ defining $\eta$ on $[0,1]$ is nonsingular by the assumption on conjugate endpoints (and is the identity at zero). As $1<b<4$, Proposition~\ref{prop:uniform} gives
\[
 r^2\lambda_\Sigma(b)
      \le\pi^2\min\{P_b,3/2\}=C_a\pi^2,
\]
contrary to the choice of $\beta$.

If $M$ is nonorientable, let $\pi:\overline M\to M$ be its orientation double cover. Take the inverse image $\overline K=\pi^{-1}(K)$, which is compact. Projection and path lifting give $d_{\overline K}=d_K\circ\pi$, so that the annulus upstairs is exactly $\overline\Omega=\pi^{-1}(\Omega)$. The absence of the specified segments lifts, since geodesics and Jacobi fields project under a local isometry. Moreover $\lambda_a^D(\overline\Omega)\ge\lambda_a^D(\Omega)$. To see this, for $z\in C_c^\infty(\overline\Omega)$ put
\[
 Z(x)=\left(\sum_{y\in\pi^{-1}(x)} z(y)^2\right)^{1/2}.
\]
The $L^2$ norm and potential term are preserved under passage from $z$ to $Z$, while $|\nabla Z|^2\le\sum_{y\in\pi^{-1}(x)}|\nabla z(y)|^2$ almost everywhere. For $\delta>0$ the smooth test function $Z_\delta=\sqrt{Z^2+\delta^2}-\delta$ is admissible downstairs when $z\ne0$. Let $\delta\downarrow0$ in its Rayleigh inequality. The gradients are bounded by $|\nabla Z|$ and the supports lie in the fixed compact set $\pi(\operatorname{supp}z)\subset\Omega$. This proves the asserted comparison. Applying the oriented estimate upstairs proves the result.
\end{proof}

\begin{proof}[Proof of Theorem~\ref{thm:local}]
Take $K=\{o\}$, $s=r/2$ and $t=R-r/2$ in Proposition~\ref{prop:annulus}. Then $t-s=R-r>0$. By \eqref{eq:halfcost}, every segment of length less than $r$ with both endpoints in this annulus stays inside $B_R(o)$. Hence the annular hypothesis follows from the ball hypothesis. Since $\lambda_a^D(B_R(o))\le\lambda_a^D(\mathcal A_{s,t}(K))$ by domain monotonicity, \eqref{eq:annulus} implies \eqref{eq:localball}.
\end{proof}

\begin{proof}[Proof of Corollary~\ref{cor:finite} and the bounds in Theorems~\ref{thm:pointwise} and~\ref{thm:exterior}]
Fix $r>\pi\sqrt{2C_a/\sigma}$ and choose $R$ satisfying \eqref{eq:netradius}. Then the right side of \eqref{eq:localball} is strictly smaller than $\sigma$. Choose $\sigma_0$ strictly between these two numbers. There is a nonempty compact set $K$ with $\lambda_a^D(M\setminus K)\ge\sigma_0$. Every ball $B_R(x)$ with $d_K(x)>R$ has Dirichlet bottom at least $\sigma_0$, so Theorem~\ref{thm:local} gives a segment in that ball. The closed $R$-neighborhood of $K$ is compact by completeness. Given any additional compact set, enlarge $K$ by that set and choose a center outside the enlarged neighborhood, which is possible by noncompactness. This proves \eqref{eq:finite} by letting $r\downarrow\pi\sqrt{2C_a/\sigma}$. For $0<a\le16/3$ we have $C_a=1$, which proves the bound in Theorem~\ref{thm:exterior}. If $\Scal_M\ge\sigma$ outside a compact set, the Rayleigh quotient gives $\Lambda_{a,\infty}(M)\ge\sigma$ for every $a>0$. Theorem~\ref{thm:pointwise} follows since $\conj(M)\le\conj_\infty(M)$.
\end{proof}

\subsection{Cylindrical examples and the threshold for finiteness}\label{sec:models}
\begin{proof}[Sharpness in Theorems~\ref{thm:pointwise} and~\ref{thm:exterior}]
Take $M=S^2(R)\times\R$. Slicing and testing with cutoffs supported in arbitrarily long intervals give $\Lambda_{a,\infty}(M)=2/R^2$ for all $a>0$. Along a unit speed geodesic the spherical component has constant speed $c\in[0,1]$. The line component of a Jacobi field is affine, as is its tangential component on the sphere when $c>0$. These components vanish identically if they vanish at both endpoints. For $c>0$ the remaining normal component in the sphere satisfies
\[
                      j''+(c/R)^2 j=0.
\]
Thus for $c>0$ the first conjugate time is $\pi R/c$. When $c=0$ the curvature term in the Jacobi equation vanishes and there is no conjugate point. A half great circle in any slice realizes the minimum $\pi R$. Translating the slice gives $\conj(M)=\conj_\infty(M)=\pi R$, so $R=\sqrt{2/\sigma}$ gives equality in both theorems.
\end{proof}

\begin{remark}
Equality in Theorem~\ref{thm:pointwise} does not imply global rigidity, even for simply connected manifolds. Let $R=\sqrt{2/\sigma}$ and consider on $M=S^2\times\R$ the metric
\[
 g_\varepsilon=f_\varepsilon(t)^2g_{S^2(1)}+dt^2,\qquad
 f_\varepsilon=R+\varepsilon\varphi,
\]
where $\varphi\in C_c^\infty(\R)$ is nonnegative and equals one on some open interval. Outside a compact set the metric is the round cylinder. Since its radial and tangential sectional curvatures are
\[
 -\frac{f_\varepsilon''}{f_\varepsilon}
 \quad\text{and}\quad
 \frac{1-(f_\varepsilon')^2}{f_\varepsilon^2},
\]
respectively, we have $\sec_{g_\varepsilon}\le R^{-2}$ for all sufficiently small $\varepsilon>0$. Rauch comparison and the cylindrical ends therefore give
\[
 \conj(M,g_\varepsilon)
 =\conj_\infty(M,g_\varepsilon)=\pi R.
\]
Nevertheless, the scalar curvature is not constant.
\end{remark}

The spectral hypothesis permits negative scalar curvature arbitrarily far out. Let $g_0$ be the unit round metric on $S^2$, let $z$ be the height function and put $g_t=e^{-2tz^2}g_0$. On $M_t=(S^2,g_t)\times\R$,
\[
 \Lambda_{a,\infty}(M_t)=\lambda_1(-a\Delta_{g_t}+2K_{g_t}),\qquad
 K_{g_t}=e^{2tz^2}(1+2t-6tz^2).
\]
Slicing gives the lower bound for the spectrum. Testing with a first eigenfunction times cutoffs on long intervals escaping to infinity gives the reverse bound. At $t=1/4$ the curvature is nonnegative and not identically zero, so the first eigenvalue is positive: a zero mode would have to be constant and vanish wherever $K_{g_t}>0$. For each fixed $a>0$ the eigenvalue stays positive by continuity for $t$ slightly larger than $1/4$, although $K_{g_t}$ is then negative near both poles.

\begin{proposition}\label{prop:endpoint}
For every $a\ge6$ and $\sigma>0$ there is an open three-manifold with $\Lambda_{a,\infty}\ge\sigma$ and no conjugate points.
\end{proposition}

\begin{proof}
Consider the complete warped product from \cite[Theorem~D(ii) and \S~5]{Liu} in dimension three,
\[
       M=\R\times T^2,\qquad g=dt^2+e^{t^2}g_{T^2},
\]
where $g_{T^2}$ is flat. The curvature operator has eigenvalues $-1-t^2,-1-t^2,-t^2$, so there are no conjugate points and $\Scal_M=-4-6t^2$. For $u=e^{-t^2/2}$ one has $\Delta u/u=-1-t^2$ and $L_6u=2u$. Integration by parts gives, for $z\in C_c^\infty(M)$,
\[
 \int_M\big(6|\nabla z|^2+(\Scal_M-2)z^2\big)\dd V
       =6\int_M u^2|\nabla(z/u)|^2\dd V.
\]
Since $u^2\dd V=dt\dd A_{T^2}$, testing with $z=u\chi((t-T)/\ell)$, $0\ne\chi\in C_c^\infty(0,1)$, gives the quotient $2+6\ell^{-2}\int_0^1|\chi'|^2/\int_0^1\chi^2$. Taking $T$ beyond any prescribed compact set and then letting $\ell\to\infty$ shows that $\Lambda_{6,\infty}(M,g)=2$. Rescaling $g$ by $2/\sigma$ multiplies all Rayleigh quotients by $\sigma/2$ and preserves nonpositive sectional curvature. Monotonicity in $a$ proves the assertion.
\end{proof}

The example has scalar curvature unbounded below. At $a=6$ this is necessary for failure of finiteness.

\begin{remark}\label{rem:six}
If instead $\Scal_M\ge -K_0$ outside a compact set, $K_0\ge0$, and $\Lambda_{6,\infty}\ge\sigma>0$, then $\conj_\infty(M)\le\pi\sqrt{3/\sigma}$. Indeed, for $0<a<6$ the interpolation $L_a=(a/6)L_6+(1-a/6)\Scal_M$ gives
\[
 \Lambda_{a,\infty}\ge (a/6)\sigma-(1-a/6)K_0
\]
by using test functions outside a common compact set, first with any lower bound strictly below $\sigma$ and then passing to the limit; compare \cite[proof of Theorem~D(i)]{Liu}. The right side is positive for $a<6$ sufficiently close to six. Apply \eqref{eq:finite} with this right side in place of $\sigma$ and let $a\uparrow6$. The uniform estimate $C_a\le3/2$ is essential for this passage.
\end{remark}

\subsection{The optimal width coefficient for annuli}\label{sec:width}
\begin{remark}\label{rem:sharpannulus}
On $M=S^2(c)\times\R$ take $K=S^2(c)\times\{0\}$, $r=\pi c$ and $s\ge r/2$. The annulus has two components, each a round cylinder of length $t-s$. There are no conjugate segments of length less than $r$. On either component the first Dirichlet eigenfunction is constant on the spherical factor and sinusoidal along the interval, so
\[
 \lambda_a^D(\mathcal A_{s,t}(K))=
       \frac{2\pi^2}{r^2}+\frac{a\pi^2}{(t-s)^2}.
\]
When $a=4$ we have $C_a=1$ and $2/\kappa_a=4$. Thus equality holds in \eqref{eq:annulus} for every width and every $c>0$. This does not assert sharpness of the remainder for balls. However, for $0<a\le16/3$ the order $R^{-2}$ of that remainder cannot be improved as $R\to\infty$ with $r$ fixed. Indeed, $B_R((x,0))\subset S^2(c)\times(-R,R)$, so its Dirichlet bottom is at least $2\pi^2/r^2+a\pi^2/(4R^2)$.
\end{remark}

\begin{proposition}\label{prop:width}
Fix $4\le a<6$. If finite constants $A_a,B_a$ give an estimate
\[
   \lambda_a^D(\mathcal A_{s,t}(K))
     \le A_a\pi^2/r^2+B_a\pi^2/(t-s)^2
\]
under the hypotheses of Proposition~\ref{prop:annulus}, then $B_a\ge 2/\kappa_a$. Thus the width coefficient in \eqref{eq:annulus} is optimal even if one allows an arbitrary finite coefficient on $r^{-2}$.
\end{proposition}

\begin{proof}
To separate the width term from the term in $r^{-2}$, we fix the width and let $r$ grow. We truncate the torical band model of \cite{HKKZ} and extend it to a complete metric. The extension must have nonpositive sectional curvature far enough beyond the annulus to control even those short geodesics that leave it between their endpoints.

Consider $M=\R\times T^2$ with metric $dx^2+w(x)^2 g_0$, where $g_0$ is flat and $w$ is smooth and positive. Write $p=w'/w$. The sectional curvatures in radial and tangential planes are $-p'-p^2$ and $-p^2$, respectively, and $\Scal=-4p'-6p^2$. On an interval $I$ put $y=wz$ for $z\in C_c^\infty(I\times T^2)$. Then $\int z^2\dd V=\int y^2\dd x\dd A_0$, and integration by parts gives
\begin{equation}\label{eq:warpform}
\begin{aligned}
 &\int_{I\times T^2}(a|\nabla z|^2+\Scal\,z^2)\dd V\\
 &\quad=\int_{I\times T^2}\left(a|y_x|^2+a w^{-2}|\nabla_0 y|^2
              +\big((a-4)p'-(6-a)p^2\big)y^2\right)\dd x\dd A_0 .
\end{aligned}
\end{equation}
Indeed, the radial energy is $a\int(y_x-py)^2\dd x\dd A_0$.

Fix $D>0$, $r>0$ and $s>r/2$. Let $I=(s,s+D)$, $m=s+D/2$ and $0<k<\pi/D$. On a neighborhood of $\overline I$ prescribe
\begin{equation}\label{eq:warpprofile}
     p(x)=\frac{a-4}{6-a}\,k\tan(k(x-m)).
\end{equation}
Thus $w$ is proportional on $I$ to $\cos(k(x-m))^{(4-a)/(6-a)}$. Here $p'\ge0$ and
\[
       (a-4)p'-(6-a)p^2=\frac{(a-4)^2}{6-a}\,k^2.
\]
Extend $p$ smoothly and nondecreasingly to the line: multiply the derivative of \eqref{eq:warpprofile} by a nonnegative cutoff equal to one near $\overline I$ and supported between its two neighboring poles, then integrate from $m$ with value zero there. For $a=4$ simply use $p=0$. Let $h$ be a primitive of this extension. On $x\ge0$ set $w=\exp(\chi h)$, where $\chi$ is smooth, zero near zero and one for $x\ge s-r/2$, and extend $w$ evenly. Thus the prescribed logarithmic derivative is unchanged on $x\ge s-r/2$. The metric is complete: a curve escaping every compact set has unbounded $x$-coordinate, and each compact slab has a smooth positive metric. On $|x|>s-r/2$ it has nonpositive sectional curvature by construction and reflection.

Take $K=\{0\}\times T^2$, so $d_K=|x|$. The annulus is the union of $I\times T^2$ and its reflection. By \eqref{eq:halfcost}, every segment of length less than $r$ with endpoints in the annulus stays in $|x|>s-r/2$. The index form there is positive on nonzero fields vanishing at the endpoints, so these segments have no conjugate endpoints. By \eqref{eq:warpform}, the Dirichlet inequality on $I$ and the constant torus mode give exactly
\[
 \lambda_a^D(\mathcal A_{s,s+D}(K))
        =\frac{a\pi^2}{D^2}+\frac{(a-4)^2}{6-a}k^2.
\]
For the upper bound one can approximate the first Dirichlet sine by compactly supported smooth functions in $H^1_0(I)$. Let $k\uparrow\pi/D$. The eigenvalue tends to $(2/\kappa_a)\pi^2/D^2$, since $a+(a-4)^2/(6-a)=2/\kappa_a$. Finally take $r\to\infty$ with $s=r$ and $D$ fixed, allowing the metric to vary. This forces $B_a\ge2/\kappa_a$.
\end{proof}

\begin{remark}\label{rem:ballloss}
For a ball of fixed radius $R$ use \eqref{eq:warpprofile} on $I=(-R,R)$ with $m=0$, $4<a<6$ and $0<k<\pi/(2R)$. Use the nondecreasing extension on the entire line and $w=e^h$, with no cutoff of $h$. This gives a complete metric of nonpositive sectional curvature. If $o\in\{0\}\times T^2$, then $B_R(o)\subset I\times T^2$ and
\[
 \lambda_a^D(B_R(o))\ge \frac{a\pi^2}{4R^2}+\frac{(a-4)^2}{6-a}k^2.
\]
Letting $k\uparrow\pi/(2R)$ shows that the supremum over these metrics is at least $\pi^2/(2\kappa_a R^2)$. For example, with $r=R/2$ the order $\kappa_a^{-1}$ in the ball bound cannot be improved as $a\uparrow6$, even for manifolds without conjugate points. This argument determines the order of divergence, not the optimal coefficient for balls.
\end{remark}

\section{Rigidity and the universal cover of a closed three-manifold}\label{sec:closed}

\begin{proof}[Proof of Corollary~\ref{cor:closed}]
By monotonicity, $\ell:=\lambda_1(L_{16/3})\ge\lambda_1(L_a)\ge\sigma$. Choose $u>0$ with $L_{16/3}u=\ell u$. Since $\pi_1(N)$ is infinite, the Riemannian universal cover $\widetilde N$ is complete and noncompact. The lifted eigenfunction $\widetilde u$ gives, for every $z\in C_c^\infty(\widetilde N)$,
\[
 \int_{\widetilde N}\left(\tfrac{16}{3}|\nabla z|^2+
 (\Scal_{\widetilde N}-\ell)z^2\right)\dd V
 =\tfrac{16}{3}\int_{\widetilde N}\widetilde u^2
                  |\nabla(z/\widetilde u)|^2\dd V\ge0.
\]
Thus $\Lambda_{16/3,\infty}(\widetilde N)\ge\ell$. Since geodesics and Jacobi fields lift and project under Riemannian coverings, Theorem~\ref{thm:exterior} gives
\[
 \conj(N)=\conj(\widetilde N)\le\pi\sqrt{2/\ell}\le\pi\sqrt{2/\sigma}.
\]
The cylinder calculation above proves the converse direction of the equality statement: if the universal cover is the indicated product, then $\conj(N)=\pi\sqrt{2/\sigma}$ and $\Scal_N\equiv\sigma$.

Suppose henceforth that $r:=\conj(N)=\pi\sqrt{2/\sigma}$. Then $\ell=\sigma$. We may pass to the orientation double cover if necessary, since it still has infinite fundamental group and the same universal cover. The lifted eigenfunction is positive and hence remains a first eigenfunction. From now on specialize the descent identity \eqref{eq:descent} to the coefficient $16/3$, so that $\phi=\tfrac83\log u$, $b=3$ and $\kappa=1/4$.

Under the pointwise bound $\Scal_N\ge\sigma$, the Rayleigh quotient and $\ell=\sigma$ would already force $u$ to be constant. Under the spectral hypothesis we recover constancy first on a sphere minimizing weighted area and then on its normal deformations.

We minimize among homotopically nontrivial spheres so that their lifts represent nonzero homology classes. The conformal metric $\widehat g=e^\phi g$ turns weighted area into ordinary area and satisfies
\[
 \Scal_{\widehat g}=e^{-\phi}\left(\Scal_g-2\Delta\phi
                       -\tfrac12|\nabla\phi|^2\right)
     =e^{-\phi}\left(\sigma+\tfrac14|\nabla\phi|^2\right)>0.
\]
It follows that $\pi_2(N)\ne0$. Indeed, if $\pi_2(N)=0$, the Hurewicz theorem would give $H_2(\widetilde N;\mathbb Z)=0$. The other reduced integral homology groups vanish since $\widetilde N$ is a simply connected noncompact three-manifold. By Whitehead's theorem $\widetilde N$ would be contractible. Thus $(N,\widehat g)$ would be a closed aspherical three-manifold of positive scalar curvature, contrary to Gromov and Lawson \cite[Theorem~8.1 and the discussion on pp.~164--165]{GrL}.

Apply Bray, Brendle, and Neves \cite[Proposition~2.2]{BBN} to $(N,\widehat g)$. There is a smooth immersion $f:S^2\to N$ minimizing $\widehat g$-area among smooth maps representing nonzero elements of $\pi_2(N)$. Thus $f$ minimizes $\area_\phi$ in $g$. All induced metrics, normals and exponential maps below refer to $g$. The normal line bundle over the parameter sphere $\Sigma=(S^2,f^*g)$ is trivial. Every smooth normal variation on $\Sigma$ preserves the homotopy class, even when $f$ double covers an embedded projective plane. Thus $H_\phi=0$ and the first eigenvalue of $J_\phi$ is nonnegative.

To apply the upper bound to deformations of $f$, we establish it for every homotopically nontrivial immersed sphere. If $f':S^2\to N$ is such an immersion and $\Sigma'=(S^2,(f')^*g)$, then
\begin{equation}\label{eq:sphere-upper}
 \lambda_{\Sigma'}(3)\le\frac{\pi^2}{r^2}
     =\frac\sigma2.
\end{equation}
A lift to $\widetilde N$ represents a nonzero integral homology class by the Hurewicz isomorphism. The group $H_2(\widetilde N;\mathbb Z)$ is torsion-free: for each $m\ge2$, noncompactness gives $H_3(\widetilde N;\mathbb Z/m)=0$, so the coefficient exact sequence makes multiplication by $m$ injective on $H_2(\widetilde N;\mathbb Z)$. The lift therefore represents a nonzero real class. Since $\conj(\widetilde N)=r$, Theorem~\ref{thm:spectral} applies to this lift with $U=\widetilde N$ whenever the eigenvalue is positive. Otherwise \eqref{eq:sphere-upper} is immediate.

On the minimizing sphere, stability gives the reverse inequality. Take a positive first eigenfunction $\rho$ of $J_\phi$ and put $p=\log\rho$. Since $J_\phi\rho\ge0$, \eqref{eq:descent} gives
\[
 (-3\Delta_\Sigma+K_\Sigma)W\ge\tfrac\sigma2 W,
 \qquad W=e^{(\phi+p)/3}.
\]
Thus $\lambda_\Sigma(3)\ge\sigma/2$, with equality by \eqref{eq:sphere-upper}. Integrating against a positive first eigenfunction shows that the inequality for $W$ is an equality everywhere. All the nonnegative terms after $L_{16/3}u/(2u)$ in \eqref{eq:descent} therefore vanish pointwise. In particular,
\[
 J_\phi\rho=0,\qquad A^\circ=0,\qquad q=H_\phi=0,\qquad
 \nabla_\Sigma p=-\tfrac14\nabla_\Sigma\phi.
\]
Thus $H=0$ and $A=0$. The lift of $f$ attains equality in Theorem~\ref{thm:spectral}, so $K_\Sigma\equiv\sigma/2$. The equation for $W$ now gives $\Delta_\Sigma W=0$. Hence $\nabla_\Sigma(\phi+p)=0$, which together with the gradient identity above forces $\phi$ and $\rho$ to be constant on $\Sigma$. Since $q=0$, we have $d\phi=0$ along $f$. The drift term in $J_\phi$ vanishes, and $J_\phi\rho=0$ forces the zeroth-order term to vanish as well. Thus $J_\phi=-\Delta_\Sigma$. These conclusions hold for every minimizing immersion.

Since $\ker J_\phi$ consists of the constants, we can prescribe the average normal displacement while requiring weighted mean curvature to be constant on each deformed sphere. This is the normal deformation of \cite[\S~3]{BBN} with the weighted mean curvature in place of the usual one; compare Wang \cite[Theorem~1.2 and Lemma~5.4]{Wang} for a related systolic rigidity argument. For small $z\in C^{2,\alpha}(\Sigma)$ consider the immersion $x\mapsto\exp_{f(x)}(z(x)\nu(x))$. Pull its weighted mean curvature $H_\phi(z)$ back to $\Sigma$, and let a bar denote the average with respect to the fixed initial area form. The map
\[
 z\longmapsto\big(H_\phi(z)-\overline{H_\phi(z)},\bar z\big)
\]
has derivative $z\mapsto(-\Delta_\Sigma z,\bar z)$ at zero. This is an isomorphism onto the product of the mean-zero subspace of $C^{0,\alpha}(\Sigma)$ and $\R$. By the implicit function theorem and elliptic regularity there is a smooth family of immersions $f_t$ with $f_0=f$, $\overline{z_t}=t$ and constant weighted mean curvature $H_{\phi,t}=\theta(t)$ on each $\Sigma_t=(S^2,g_t)$, where $g_t=f_t^*g$. The initial speed solves $-\Delta_\Sigma\dot z_0=0$ and $\overline{\dot z_0}=1$, hence $\dot z_0=1$. Thus $\rho_t=\langle\partial_t f_t,\nu_t\rangle>0$ for small $|t|$. Since the tangential derivative of $H_{\phi,t}$ vanishes,
\[
                    J_{\phi,t}\rho_t=\theta'(t).
\]
We can now use the normal speed itself in \eqref{eq:descent}. Each $f_t$ is homotopic to $f$, so \eqref{eq:sphere-upper} still applies. If $\theta'(t)>0$, the term $J_{\phi,t}\rho_t/\rho_t$ in \eqref{eq:descent} would be strictly positive, giving $\lambda_{\Sigma_t}(3)>\sigma/2$. Hence $\theta'\le0$. Since $\theta(0)=0$ and
\[
 \frac{d}{dt}\area_\phi(f_t)
       =\theta(t)\int_{\Sigma_t}e^\phi\rho_t\dd A_{g_t},
\]
we have $\area_\phi(f_t)\le\area_\phi(f)$ on both sides of zero. Minimality forces equality, so $\theta\equiv0$ and every $f_t$ is again minimizing.

It follows that the second fundamental form $A_t$ vanishes, $d\phi=0$ along each $f_t$ and $-\Delta_{\Sigma_t}\rho_t=0$. Hence $\rho_t$ is constant on each sphere. Write $\partial_t f_t=\rho_t\nu_t+df_t(X_t)$. Replace $f_t$ by $f_t\circ\psi_t$, where $\dot\psi_t=-X_t\circ\psi_t$ and $\psi_0=\mathrm{id}$, and set $s(t)=\int_0^t\rho_\tau\dd\tau$. The velocity is now the unit normal. Since $\partial_s g_s=2A_s=0$ in these coordinates, the resulting map pulls $g$ back to $g_\Sigma+ds^2$. Since $d\phi=0$ along every slice, the pullback of $\phi$ is constant on the product. The local isometry does not require the initial sphere to be embedded.

It remains to extend this product along the normal geodesics. By completeness the map
\[
       F:\Sigma\times\R\longrightarrow N,\qquad
       F(x,s)=\exp_{f(x)}(s\nu(x))
\]
is defined for all $s$. On the maximal open interval about zero where $F^*g=g_\Sigma+ds^2$ and $\phi\circ F$ is constant, each slice has the same minimum weighted area. At a finite endpoint $s_0$, smoothness preserves these identities on the limiting slice. That slice is still an immersion homotopic to $f$ and still minimizes weighted area. Apply the local splitting there with normal $\partial_s F(\cdot,s_0)$. The resulting local isometry $G$ satisfies $G(x,\tau)=F(x,s_0+\tau)$ by uniqueness of geodesics, contradicting maximality. Thus $F$ is a local isometry on the entire complete product and hence a covering. Since $\Sigma$ is round of curvature $\sigma/2$, its product with $\R$ is the claimed simply connected cover.
\end{proof}

The hypothesis on $\pi_1(N)$ is weaker than $H_1(N;\mathbb Q)\ne0$, even in the equality case. On $S^2(R)\times\R$ the involutions $(x,t)\mapsto(-x,-t)$ and $(x,t)\mapsto(-x,1-t)$ generate an infinite dihedral group acting freely and cocompactly: their product translates the line by one and every element outside the translation subgroup acts antipodally on the sphere. The quotient has $H_1(N;\mathbb Z)=(\mathbb Z/2\mathbb Z)^2$. In contrast, the round lens spaces $L(p,1)$ have arbitrarily large finite fundamental groups, $\lambda_1(L_a)=6$ and $\conj=\pi$.

\section*{Acknowledgements}
This work was partially supported by the National Natural Science Foundation of China (12501064), the China Postdoctoral Science Foundation (2025M773075, 2025T002TJ, GZC20252016) and the Nankai Zhide Foundation.

\section*{AI Disclosure}
During the preparation of this work, the author used AI tools to review parts of the proofs, check references, and improve the exposition. In particular, ChatGPT (OpenAI) assisted with the endpoint hypothesis in \eqref{eq:exp} and with the variable-coefficient circle estimate and its one-dimensional limitation in Section~\ref{sec:curve}. The author takes full responsibility for the content of this paper.

\end{document}